\documentclass[12pt, reqno]{amsart}
\usepackage[margin=2cm,vmargin=1.85cm]{geometry}
\usepackage{amsmath,amsbsy,amssymb,amsbsy,amstext,verbatim,amsthm,mathrsfs,tikz-cd,adjustbox}
\usepackage[colorlinks=true,linkcolor=blue,citecolor=blue,urlcolor=blue]{hyperref}

\theoremstyle{plain}
\newtheorem{thm}{Theorem}[section]

\newtheorem{lemma}[thm]{Lemma}
\newtheorem{prop}[thm]{Proposition}

\newtheorem{defn}[thm]{Definition}

\newtheorem{definition}[thm]{Definition}

\theoremstyle{definition}
\newtheorem{remark}[thm]{Remark}

\newtheorem{example}[thm]{Example}

\theoremstyle{remark}

\makeatletter
\def\makeCal#1{\expandafter\newcommand\csname c#1\endcsname{\mathcal{#1}}}
\def\makeBB#1{\expandafter\newcommand\csname b#1\endcsname{\mathbb{#1}}}
\def\makeFrak#1{\expandafter\newcommand\csname f#1\endcsname{\mathfrak{#1}}}
\count@=0 \loop \advance\count@ 1 \edef\y{\@Alph\count@}
\expandafter\makeCal\y \expandafter\makeBB\y \expandafter\makeFrak\y
\ifnum\count@<26 \repeat

\newcommand {\id}{\operatorname{id}}

\newcommand{\coker}{\operatorname{coker}}

\newcommand {\Hom}{\operatorname{Hom}}

\renewcommand {\>}{\rangle}

\newcommand{\tensor}{\otimes}
\renewcommand{\O}{\mathscr{O}}
\newcommand{\Oc}{\mathscr{O}_{\bC^*}}
\newcommand{\isom}{\cong}

\newcommand{\GL}{\operatorname{GL}}
\newcommand{\lra}{\longrightarrow}
\newcommand{\lRa}[1]{\stackrel{#1}{\longrightarrow}}
\newcommand{\forg}{\operatorname{for}}
\renewcommand{\leq}{\leqslant}
\renewcommand{\geq}{\geqslant}
\newcommand{\Ext}{\operatorname{Ext}}
\newcommand{\Coh}{\operatorname{coh}}
\newcommand{\into}{\hookrightarrow}
\newcommand{\onto}{\twoheadrightarrow}
\newcommand{\vect}{\operatorname{vect}}
\renewcommand{\mod}{\operatorname{mod}}
\newcommand{\qdm}{\mathrm{qdm}}

\newcommand{\Filt}{\mathrm{Filt}}
\begin{document}

\title{Riemann-Hilbert for linear $q$-difference equations}
\author{Tom Bridgeland}
\address{School of Mathematical and Physical Sciences, University of Sheffield, Sheffield S3 7RH, UK}
\email{t.bridgeland@sheffield.ac.uk}
\author{Marius van der Put}
\address{Bernoulli Institute, Nijenborgh 9, 9747 AG Groningen, the Netherlands}
\email{m.van.der.put@rug.nl}

\begin{abstract}
Let $q\in \bC^*$ with $|q|<1$. We establish an analogue of the Riemann-Hilbert correspondence for linear $q$-difference equations on $\bC^*$. Namely, we prove that the category of $q$-difference modules over $\bC[z^\pm]$ is equivalent to the category of holomorphic vector bundles on the elliptic curve $\bC^*/q^{\bZ}$ equipped with two filtrations, whose factors are semistable bundles of strictly increasing slope. The two filtrations encode the behaviour of solutions near $z=0$ and $z=\infty$. The statement is due to Kontsevich and Soibelman; our proof relies on results of van der Put and Reversat and of Sauloy.
\end{abstract}

\maketitle
\setcounter{tocdepth}{1}

\section{Introduction}

Fix $q\in \bC^*$ with $0<|q|<1$. A linear $q$-difference equation is an equation of the form
\begin{equation}\label{one}s(qz)=\Lambda(z)\, s(z)\end{equation}
for a meromorphic map $s\colon \bC^*\to \bC^n$, where $\Lambda(z)\in \GL_n(\bC(z))$ is an invertible matrix of rational functions. The study of such equations has a long history: we refer to the book of Sauloy \cite{sauloybook} for a historical introduction and a comprehensive account of the modern theory. We call the equation \eqref{one} global if $\Lambda(z)\in \GL_n(\bC[z^\pm])$, that is, if the entries of $\Lambda$ and $\Lambda^{-1}$ are Laurent polynomials, and say that it has singularities otherwise.

Consider the action of $\bZ$ on $\bC^*$ generated by  the multiplication map $m_q\colon z\mapsto qz$.  A $q$-difference connection  is defined to be a $\bZ$-equivariant  algebraic vector bundle on $\bC^*$. Equivalently a $q$-difference connection is an algebraic vector  bundle $F$ on $\bC^*$ equipped with a bundle isomorphism $\lambda\colon F\to m_q^*(F)$.
Since any algebraic bundle on $\bC^*$ is trivial we can choose a basis of sections of $F$,
 and the isomorphism $\lambda$ is represented by a matrix $\Lambda\in \GL_n(\bC[z^{\pm}])$, where $n$ is the rank of $F$. A holomorphic section $s$ of $F$ over $\bC^*$ is then $\bZ$-invariant, in the sense that $\lambda(s)=m_q^*(s)$, precisely if it satisfies the global linear $q$-difference equation \eqref{one}.

A more algebraic approach goes via  the non-commutative algebra \[\bC[z^{\pm}][\Phi^\pm]:=\bC\<z^{\pm},\Phi^{\pm}\>/(\Phi z - q z \Phi ).\]
Given a $q$-difference connection $(F,\lambda)$, the space $M=H^0(\bC^*,F)$ becomes a left module over this algebra by setting $(\Phi\cdot s)(z)=\lambda^{-1}(s(qz))$.
This defines an equivalence of categories between $q$-difference connections and left $\bC[z^{\pm}][\Phi^\pm]$-modules which are free of finite rank as  $\bC[z^{\pm}]$-modules. We call such modules $q$-difference modules over $\bC[z^\pm]$, and denote the category of them by $\qdm/\bC[z^\pm]$. In terms of a basis, $\Phi$ is described by the matrix $A=\Lambda^{-1}$.

There are obvious variations on the definition of $\qdm/\bC[z^\pm]$ obtained by replacing  $\bC[z^{\pm}]$  by another ring $R$ of functions preserved by pullback along $m_q$, for example, the field $\bC(z)$ of rational functions, or the field $K_0=\bC(\{z\})$ of germs of meromorphic functions at $z=0$. We denote the resulting categories by $\qdm/R$. In particular, a linear $q$-difference equation with singularities defines an object of $\qdm/\bC(z)$.

 In the category of complex manifolds the quotient $C_q=\bC^*/q^{\bZ}$ exists and is an elliptic curve. A $q$-difference connection on $\bC^*$ determines a  $\bZ$-equivariant holomorphic bundle on $\bC^*$, and hence a holomorphic bundle  $E$ on the quotient $C_q$. The $q$-difference connection contains more information than the associated bundle $E$ on $C_q$ however. Sauloy \cite{sauloy} showed that every $q$-difference module over the field $K_0$ has a canonical filtration by slopes. Applying this at the points $z=0$ and $z=\infty$ gives two canonical filtrations of the bundle $E$, which reflect the growth rates of sections near these points. 

Denote by $r(E)$ and $d(E)$   the \emph{rank} and \emph{degree} of a coherent sheaf $E\in \Coh(C_q)$. We define the slope  $\mu(E)=d(E)/r(E)$, where a torsion sheaf is taken to have slope $+\infty$.  Recall that a nonzero sheaf $E\in \Coh(C_q)$ is \emph{semistable} if all proper subsheaves $0\neq A\subsetneq E$ satisfy $\mu(A)\leq \mu(E)$, and \emph{stable} if this inequality is always strict. 

An ascending filtration of a coherent sheaf $E\in \Coh(C_q)$ is an increasing collection of subsheaves $F^{\leq \mu} E\subset E$ indexed by $\mu\in \bQ$ such that
\begin{itemize}
\item[(i)] there are rational numbers $\mu_1<\cdots<\mu_k$ such that $F^{\leq \mu} E=0$ for $\mu<\mu_1$, $F^{\leq \mu} E=F^{\leq \mu_i}E$ for $\mu_i\leq \mu<\mu_{i+1}$, and $F^{\leq \mu} E=E$ for $\mu\geq \mu_k$;
\item[(ii)] for all $\mu\in \bQ$ the quotient $S_\mu=F^{\leq \mu} E/F^{<\mu} E$ is either zero or semistable of slope $\mu$, where $F^{<\mu}E:=F^{\leq \lambda}E$ for any $\lambda<\mu$ sufficiently close to $\mu$.
\end{itemize}

Note that the condition on the slopes is the opposite of the one defining the Harder-Narasimhan filtration, and a given sheaf usually has many ascending filtrations.

The two canonical filtrations of the bundle $E$ associated to a $q$-difference connection are ascending filtrations in this sense, and their factors are all locally-free.

Let us denote by $\vect(C_q)^{++}$ the category of vector bundles on $C_q$ equipped with two ascending filtrations, all of whose factors  are vector bundles.  The morphisms in the category are  maps of bundles which preserve both filtrations.

\begin{thm}[$=$ Theorem \ref{main}]
\label{qrh}
Sending a $q$-difference connection to the bundle $E$ equipped with its two canonical ascending filtrations defines an equivalence of categories
\[\qdm/\bC[z^\pm] \isom \vect(C_q)^{++}.\]
\end{thm}

This result is an analogue of the Riemann-Hilbert correspondence for $q$-difference connections. The statement is due to Kontsevich and Soibelman  (see e.g. \cite{Ktalk}, \cite[Section 1.5.1]{Moch}). The aim of this paper is to give a proof, which relies on results of van der Put and Reversat \cite{vdP} and Sauloy \cite{sauloy}.

There is a second version of Theorem \ref{qrh} which applies to $q$-difference modules over the field $\bC(z)$. Such a module again has canonical filtrations associated to the points $z=0$ and $z=\infty$, but these are now ascending filtrations of two different bundles on $C_q$, which are identified only at the generic point of $C_q$. Let us denote by $\vect(C_q)^{+|+}$ the category whose objects are triples $(E_0,E_\infty,\theta)$ consisting of two vector bundles on $C_q$, each equipped with an ascending filtration whose factors are vector bundles, together with an isomorphism $\theta$ between the generic fibres of $E_0$ and $E_\infty$. The morphisms are pairs of maps of bundles which preserve the filtrations and commute with the isomorphisms $\theta$.

\begin{thm}[$=$ Theorem \ref{mainrat}]
\label{qrhrat}
The equivalence of Theorem \ref{qrh} extends to an equivalence
\[\qdm/\bC(z) \isom \vect(C_q)^{+|+}.\]
\end{thm}

The category $\vect(C_q)^{+|+}$ can equivalently be described as a category of vector bundles equipped with two ascending filtrations in an extended sense, in which the last factor of each filtration is allowed to be a torsion sheaf, subject to a compatibility condition: see Remark \ref{torsionremark}.

There should also be a third version of Theorem \ref{qrh} which relates holonomic $\bC[z^\pm][\Phi^\pm]$-modules to coherent sheaves on $C_q$ with two ascending filtrations. We do not consider this here.

\subsection*{Outline of the proof}
Let $\O_0$ and $\O_\infty$ denote the rings of functions which are holomorphic on $\bC^*$ and extend meromorphically over $0$ and $\infty$ respectively, and let $\Oc$ be the ring of holomorphic functions on $\bC^*$. The category $\qdm/\Oc$ is equivalent to the category of vector bundles on $C_q$. The proof of Theorem \ref{qrh} has three steps.

First, the base-change functor $\qdm/\O_0\to \qdm/K_0$ is an equivalence (Lemma \ref{equiv}). Together with the results of Sauloy \cite{sauloy} this shows that every object of $\qdm/\O_0$ has a unique ascending filtration, whose factors are pure in the sense that their Newton polygons have a single slope (Theorem \ref{above}).

Second, base-change from $\O_0$ to $\Oc$ defines an equivalence between $\qdm/\O_0$ and the category of vector bundles on $C_q$ equipped with a single ascending filtration (Theorem \ref{sunny}). This is the heart of the argument. It is proved using an abstract criterion for a functor between categories of filtered objects to be an equivalence (Theorem \ref{abs}), whose hypotheses are checked using the classification of pure modules and the computation of extension groups in \cite{vdP}.

Applying these two steps at $z=0$, and their analogues at $z=\infty$, gives the two canonical ascending filtrations of Theorem \ref{qrh}.

Third, the square of base-change functors relating the rings $\bC[z^\pm]$, $\O_0$, $\O_\infty$ and $\Oc$ is a fibre product of categories (Theorem \ref{fibre}). This is a consequence of the Birkhoff factorisation of invertible matrices of holomorphic functions on $\bC^*$. Combining the three steps gives Theorem \ref{qrh}.

The proof of Theorem \ref{qrhrat} follows the same pattern, with the rings $\O_0$, $\O_\infty$ and $\Oc$ replaced by the fields of meromorphic functions on $\bP^1\setminus\{\infty\}$, $\bP^1\setminus\{0\}$ and $\bC^*$.

\subsection*{Notation}
In the main text we work with $q$-difference modules over $\Oc$ rather than vector bundles on $C_q$. Thus the categories $\vect(C_q)^{++}$ and $\vect(C_q)^{+|+}$ appear as $(\qdm/\Oc)^{++}$ and $(\qdm/\Oc)^{+|+}$.

\subsection*{Acknowledgements}
The first author would like to thank Pierrick Bousseau and Fabrizio Del Monte for many useful conversations.

\subsection*{Use of AI tools} This paper was written by the authors. After the draft was complete, we used Anthropic's Claude to read the manuscript. It found a minor logical error, which the authors then corrected. The authors take full responsibility for the contents of the paper.

\section{Preliminaries}
\label{prelim}

Throughout the paper we fix $q\in \bC^*$ with $0<|q|<1$. 

\subsection{$q$-difference modules}

We consider the following algebras:
\begin{itemize}
\item the algebra $\bC[z^{\pm}]$ of algebraic functions on $\bC^*$,
\item the algebra $\O_0$ of meromorphic functions on $\bP^1\setminus\{\infty\}$ which are holomorphic on $\bC^*$,
\item the algebra $\O_\infty$ of meromorphic functions on $\bP^1\setminus\{0\}$ which are holomorphic on $\bC^*$,
\item the algebra $\Oc$ of holomorphic functions on $\bC^*$,
\item the field $K_0=\bC(\{z\})$ of convergent Laurent series $\sum_{n=-N}^\infty a_n z^{n}$,
\item the field $K_\infty=\bC(\{z^{-1}\})$ of convergent Laurent series $\sum_{n=-N}^\infty a_n z^{-n}$.
\end{itemize}

\begin{equation}\label{diagram}
\begin{tikzcd}[column sep=small, row sep=tiny]
&&K_0 \\
&  \O_0\arrow[ur, hook] \arrow[dr, hook] & \\
\bC[z^\pm] \arrow[ur, hook] \arrow[dr, hook] & &  \Oc \\
& \O_\infty \arrow[dr, hook]\arrow[ur, hook] &  
\\&&K_\infty \\
\end{tikzcd}
\end{equation}

Consider now the automorphism $m_q\colon \bC^*\to \bC^*$ defined by $z\mapsto qz$. It defines an action of $\bZ$ on the complex manifold $\bC^*$. Each of the above algebras $R$ has an action of $\bZ$ generated by the automorphism $m_q^*\colon R\to R$ induced by pullback of functions along $m_q$. The associated skew group algebra is the non-commutative $R$-algebra \[R[\Phi^\pm]:=\bigoplus_{n\in \bZ} R\cdot \Phi^n,\qquad (r_1\cdot \Phi^{n_1})*(r_2\cdot \Phi^{n_2})=r_1\cdot (m_q^*)^{n_1}(r_2)\cdot \Phi^{n_1+n_2}.\]

We denote by $\mod R[\Phi^{\pm}]$ the abelian category of left $R[\Phi^\pm]$-modules, and by
\begin{equation}
\label{subcat}\qdm/R\subset \mod R[\Phi^{\pm}]\end{equation} the full subcategory  consisting of modules which are free and finitely-generated as $R$-modules. We refer to the objects of $\qdm/R$ as $q$-difference modules over $R$.

Given  $M\in \qdm/R$  we can choose a basis and write $M=\bigoplus_{i=1}^n R e_i$. Then \[\Phi(e_j)=\sum_{i} A_{ij}(z)\cdot e_i,\]
with $A=(A_{ij})\in \GL_n(R)$. Given two  objects $M_i=(R^{\oplus n_i},A_i)$ presented in this way, a map $M_1\to M_2$ is represented by an $R$-valued matrix $P\in \Hom_R(R^{\oplus n_1},R^{\oplus n_2})$ satisfying \begin{equation}
\label{back}P\cdot A_1= A_2\cdot m_q^*(P).\end{equation}

For each inclusion $R_1\subset R_2$ in the diagram \eqref{diagram} there is an inclusion $R_1[\Phi^{\pm}]\subset R_2[\Phi^\pm]$, and a base-change functor
\[R_2[\Phi^\pm]\tensor_{R_1[\Phi^\pm]} -\colon \mod R_1[\Phi^\pm]\lra \mod R_2[\Phi^\pm].\]
This restricts to a functor on the categories of $q$-difference modules which we denote 
\begin{equation}
\label{basechange}R_2\tensor_{R_1} -\colon \qdm/R_1\lra \qdm/R_2.\end{equation}
Note that it  sends a representative $(R_1^{\oplus n},A)$ to $(R_2^{\oplus n},A)$, where $A\in \GL_n(R_1)$ is viewed as an element of $\GL_n(R_2)$ via the inclusion $R_1\subset R_2$. 

In particular we introduce the notation
\begin{equation}
\label{uv}U_0\colon \qdm/\bC[z^\pm]\to \qdm/\O_0, \qquad V_0\colon \qdm/\O_0\to \qdm/\Oc,\end{equation}
for the base-changes corresponding to the inclusions  $\bC[z^\pm]\subset \O_0\subset \Oc$, 
and similarly  for the functors $U_\infty$, $V_\infty$ defined by $\bC[z^\pm]\subset \O_\infty\subset \Oc$.

\begin{remark}
\label{iotarem}
The isomorphism of rings $\O_\infty\to \O_0$ sending $f(z)$ to $f(z^{-1})$ intertwines the automorphism $m_q^*$ of $\O_\infty$ with the automorphism $(m_q^*)^{-1}$ of $\O_0$. Given $M\in \qdm/\O_\infty$ we therefore obtain an object $\iota(M)\in \qdm/\O_0$ with the same underlying abelian group, on which $\O_0$ acts via this isomorphism, and $\Phi$ acts by $\Phi^{-1}$. This defines an equivalence $\iota\colon \qdm/\O_\infty\to \qdm/\O_0$. The same construction defines an equivalence $\iota\colon \qdm/K_\infty\to \qdm/K_0$, and auto-equivalences $\iota$ of $\qdm/\bC[z^\pm]$ and $\qdm/\Oc$, and there are isomorphisms of functors
\begin{equation}
\label{iota}\iota\circ U_\infty\isom U_0\circ \iota, \qquad \iota\circ V_\infty\isom V_0\circ \iota.\end{equation}
Under the equivalence of Prop. \ref{ellcurve} below, the functor $\iota$ on $\qdm/\Oc$ corresponds to pullback along the automorphism of $C_q$ induced by $z\mapsto z^{-1}$. We shall use this symmetry to deduce statements about $\O_\infty$, $U_\infty$ and $V_\infty$ from the corresponding statements about $\O_0$, $U_0$ and $V_0$.
\end{remark}

The quotient of $\bC^*$ by the action of $\bZ$ generated by $m_q$ is the elliptic curve $C_q=\bC^*/q^{\bZ}$. We denote by  $\pi\colon \bC^*\to C_q$ the quotient map and by $\vect(C_q)$ the category of holomorphic  vector bundles on $C_q$. Note that since $C_q$ is a projective variety this is equivalent to the category of algebraic vector bundles on $C_q$.

A $q$-difference module over $\Oc$ is equivalent data to a holomorphic vector bundle on $\bC^*$ equipped with a lift of the $\bZ$-action. 
The following result is then standard; see \cite[Section 2]{vdP}. It relies on the fact that every holomorphic vector bundle on a non-compact Riemann surface is trivial \cite[Section 30]{forster}.

\begin{prop}
\label{ellcurve}
Pulling back via the quotient map  and taking global sections gives an equivalence
\begin{equation}
\label{ellcurve2}H^0(\bC^*,\pi^*(-))\colon \vect(C_q)\to \qdm/\Oc.\end{equation}
Under this equivalence a sequence of vector bundles is exact precisely if the corresponding sequence of $\Oc$-modules is exact. The equivalence also preserves tensor products and duals.
\end{prop}

\subsection{Categorical properties}

In this section we show that for each of the algebras $R$ appearing in \eqref{diagram} the category $\qdm/R$ is a rigid, symmetric, monoidal category, and that, with the single exception of $R=\Oc$, it is moreover an abelian category.

Given $M_1,M_2\in \qdm/R$  we define the tensor product $M_1\tensor M_2\in \qdm/R$ to be the $R$-module $M_1\tensor_R M_2$ equipped with the $R[\Phi^{\pm}]$-module structure  defined by the formula $\Phi\cdot(m_1\tensor_R m_2)=(\Phi\cdot m_1)\tensor (\Phi\cdot m_2)$. The object $R$ equipped with the  $\bZ$-action induced by $m_q^*$ is the unit object for this tensor product.

An object $M\in \qdm/R$  also has a dual  $M^\vee\in \qdm/R$. It is defined as the $R$-module $M^\vee=\Hom_R(M,R)$ equipped with the $R[\Phi^{\pm}]$-module structure   defined by the formula $(\Phi\cdot f)(m)=m_q^*\big(f(\Phi^{-1}\cdot m)\big)$.

Putting these two constructions together gives the category $\qdm/R$ the structure of  a rigid, symmetric, monoidal category. In particular, for any $M,N\in \qdm/R$ we have the formula
\begin{equation}
\label{homtens}
\Hom(M,N)=\Hom(R,M^\vee\tensor N).\end{equation}
Note that the base-change functors \eqref{basechange} preserve tensor products and duals.

\begin{lemma}
\label{abelian}
Suppose that $R$ is any of the algebras appearing in \eqref{diagram} except $\Oc$. Then the subcategory $\qdm/R\subset \mod R[\Phi^{\pm}]$ is closed under kernels, cokernels and extensions and is therefore an abelian category. In particular, a sequence in $\qdm/R$ is exact precisely if it is exact as a sequence of $R$-modules.
\end{lemma}

\begin{proof}
An extension of free, finitely-generated $R$-modules is again free and finitely-generated, so $\qdm/R$ is closed under extensions for any $R$. If $R$ is one of the fields $K_0$, $K_\infty$ the remaining claims are clear. Suppose next that $R=\bC[z^\pm]$.
Since $R$ is Noetherian, the kernel and cokernel of a map between finitely-generated $R$-modules are again finitely-generated. What remains to be shown is that any module $M\in \mod R[\Phi^\pm]$ which is finitely-generated as an $R$-module is automatically free.  We then have the following argument taken from \cite[Section 4]{vdP}.

Suppose $M$ is finitely-generated. Consider the torsion submodule $T\subset M$ and the annihilator ideal $I=\operatorname{ann}(T)$. Since $T$ is finitely-generated and torsion we have $I\neq 0$. Then the relation $\Phi\cdot r=m_q^*(r)\cdot \Phi$ shows that $T$ is in fact an $R[\Phi^\pm]$-submodule, and $I$ is  invariant under $m_q^*$. The zero set of $I$ in $\bC^*$ is therefore a finite subset which is invariant under multiplication by $q$, and so is empty. Thus $I=R$ and $T=0$, so $M$ is  torsion-free, and hence free.

Finally suppose that $R=\O_0$; the case $R=\O_\infty$ is identical. The ring of entire functions is a B{\'e}zout domain, i.e. every finitely-generated ideal is principal \cite{helmer}, and hence so is its localisation $\O_0$. We shall use the fact that a finitely-generated torsion-free module $M$ over a B{\'e}zout domain $R$ is free. To see this, note first that since $M$ is torsion-free it embeds in the finite-dimensional vector space $K\tensor_R M$, where $K$ is the fraction field of $R$. Choosing a basis of this space, and dividing it by a common denominator of the coefficients of a finite set of generators of $M$, gives an embedding $M\subset R^{\oplus n}$. We now argue by induction on $n$. The image of $M$ under the projection to the last factor of $R^{\oplus n}$ is a finitely-generated ideal, hence principal, hence either zero or free of rank one. In the latter case the projection splits, so $M\isom M'\oplus R$ with $M'=M\cap R^{\oplus (n-1)}$ a direct summand of $M$, hence finitely-generated, and $M'$ is free by induction.

Let $f\colon M\to N$ be a morphism in $\qdm/\O_0$. The image $f(M)\subset N$ is finitely-generated and torsion-free, hence free. Since $f(M)$ is free, the surjection $M\to f(M)$ splits, so $\ker(f)$ is a direct summand of $M$. It is therefore finitely-generated and torsion-free, hence free. Now let $C=\coker(f)$ and let $T\subset C$ be the torsion submodule. Since $C/T$ is finitely-generated and torsion-free it is free, so $C\isom T\oplus C/T$ as $R$-modules, and it remains to show that $T=0$.

As before, $T$ is an $R[\Phi^\pm]$-submodule of $C$. It is a finitely-presented $R$-module, being a direct summand of $C=N/f(M)$. Its zeroth Fitting ideal $\operatorname{Fitt}_0(T)$, generated by the maximal minors of a presentation matrix, is therefore finitely-generated, hence principal, generated by some $g\in \O_0$. Recall \cite[Section 20.2]{eisenbud} that $\operatorname{Fitt}_0(T)$ is independent of the choice of presentation, and that it contains a power of the annihilator of $T$ and is contained in it. Thus $g\neq 0$ because $T$ is torsion, and $T=0$ precisely if $g$ is a unit. If the matrix $Q$ presents $T$ with respect to generators $t_1,\dots,t_b$ then $m_q^*(Q)$ presents $T$ with respect to the generators $\Phi(t_1),\dots,\Phi(t_b)$. Since $\operatorname{Fitt}_0(T)$ does not depend on the presentation, the functions $g$ and $m_q^*(g)$ generate the same ideal, and so the zero set $Z\subset \bC^*$ of $g$ is invariant under multiplication by $q^{\pm 1}$. But $g=z^{-N}\cdot h$ with $h$ a nonzero entire function, so $Z$ is a closed discrete subset of $\bC$, whereas a non-empty subset of $\bC^*$ invariant under multiplication by $q$ accumulates at $0$. Hence $Z$ is empty, $g$ is a unit in $\O_0$, and $T=0$.
\end{proof}

\begin{remark}
\label{serrerem}
When $R=\bC[z^\pm]$ or $R$ is one of the fields $K_0$, $K_\infty$, the statement of Lemma \ref{abelian} can be strengthened: $\qdm/R$ is a Serre subcategory of $\mod R[\Phi^\pm]$, i.e. it is also closed under subobjects and quotients. Indeed $R$ is Noetherian, so any $R[\Phi^\pm]$-submodule of a finitely-generated $R$-module is finitely-generated, and hence free by the argument of the proof.
\end{remark}

\begin{remark}
\label{ocrem}
The conclusion of Lemma \ref{abelian} does not hold for $R=\Oc$: by Prop. \ref{ellcurve}, the category $\qdm/\Oc$ is equivalent to the category of vector bundles on an elliptic curve, which is not abelian. The above proof breaks down at the last step, since theta functions are elements of $\Oc$ whose zero sets are non-empty and invariant under multiplication by $q$.
\end{remark}

We call a sequence in $\qdm/\Oc$ exact if the corresponding sequence of vector bundles is exact, and we define the groups $\Hom$ and $\Ext^p$ in $\qdm/\Oc$ to be the corresponding groups in the abelian category $\Coh(C_q)$ of coherent sheaves on $C_q$.

The base-change functors \eqref{basechange} are exact, because a short exact sequence of free modules splits, and so remains exact after base-change.

Given $M\in \mod R[\Phi^\pm]$ the action of $\Phi$ defines a $\bC$-linear map $\Phi\colon M\to M$. This map is not $R$-linear, and we consider the complex vector spaces   \[H^0(M):=\ker(\Phi-1)\qquad H^1(M):=\coker(\Phi-1).\]
Note that these are not $R$-modules in general. When $R=\Oc$ they are identified, under the equivalence of Prop. \ref{ellcurve}, with the cohomology groups of the corresponding vector bundle on $C_q$ \cite[Lemma 2.1]{vdP}.

\begin{lemma}
\label{exts}
Let $R$ be any of the algebras appearing in \eqref{diagram}. For objects $M,N\in \qdm/R$  there are relations
\[\Hom(M,N)\isom H^0(M^\vee\tensor N), \qquad \Ext^1(M,N)\isom H^1(M^\vee\tensor N),\]
and all higher $\Ext$-groups vanish. In particular, for $R\neq \Oc$ the abelian category $\qdm/R$ has global dimension $\leq 1$.\footnote{An abelian category $\cA$ is said to have \emph{global dimension} $\leq k$ if $\Ext^p_{\cA}(M,N)=0$ for all objects $M,N\in \cA$ and all $p>k$.}
\end{lemma}

\begin{proof}For $M\in \qdm/R$ the relation \eqref{homtens} holds for arbitrary modules $N\in \mod R[\Phi^\pm]$, and is functorial in $N$. The functor $M^\vee\tensor_R -$ on $\mod R[\Phi^\pm]$ is exact and has an exact left adjoint $M\tensor_R -$, so it preserves injective objects. Thus passing to right derived functors \eqref{homtens} also holds when $\Hom$ is replaced by $\Ext^p$ on both sides. Thus we can reduce the statement of the Lemma to the case $M=R$.

Right multiplication by $\Phi-1$ gives a resolution
\[0\lra R[\Phi^\pm]\lRa{\cdot(\Phi-1)} R[\Phi^\pm]\lRa{\epsilon} R\lra 0, \qquad \epsilon\Big(\sum_n r_n\cdot \Phi^n\Big)=\sum_n r_n,\]
of the unit object $R$ by free left $R[\Phi^\pm]$-modules. Applying $\Hom_{R[\Phi^\pm]}(-,N)$ shows that the groups $\Ext^p(R,N)$ are the cohomology groups of the two-term complex $\Phi-1\colon N\to N$, which gives the stated relations for the $\Ext$-groups computed in the category $\mod R[\Phi^\pm]$.

Suppose that $R\neq \Oc$. The $\Hom$ groups in $\qdm/R$ and $\mod R[\Phi^\pm]$ coincide by definition, and since $\qdm/R$ is closed under extensions in $\mod R[\Phi^\pm]$ by Lemma \ref{abelian}, so do the groups $\Ext^1$. By the snake lemma, a short exact sequence $0\to N'\to N\to N''\to 0$ in $\qdm/R$ induces a surjection $H^1(M^\vee\tensor N)\to H^1(M^\vee\tensor N'')$, so the functor $\Ext^1(M,-)$ on $\qdm/R$ is right exact. In any abelian category this implies that the groups $\Ext^p$ vanish for $p\geq 2$.

Finally suppose that $R=\Oc$. An extension of vector bundles on $C_q$ is again a vector bundle, and an extension of objects of $\qdm/\Oc$ in $\mod \Oc[\Phi^\pm]$ again lies in $\qdm/\Oc$. Thus under the equivalence of Prop. \ref{ellcurve} the groups $\Hom$ and $\Ext^1$ computed in the category of coherent sheaves on $C_q$ coincide with those computed in $\mod \Oc[\Phi^\pm]$. The higher $\Ext$-groups between coherent sheaves vanish because $C_q$ is a smooth curve.
\end{proof}

\subsection{An extension lemma}

In this section we show that a $q$-difference module over the field $K_0$ of germs of meromorphic functions at $z=0$ extends uniquely to a $q$-difference module over the ring $\O_0$ of functions holomorphic on $\bC^*$ and meromorphic at $0$.

\begin{lemma}
\label{equiv}
The base-change functor
\begin{equation}
\label{thisone}G_0\colon \qdm/\O_0\to \qdm/ K_0, \end{equation}
is an equivalence of categories.
\end{lemma}

\begin{proof}
 We first show that  $G_0$ is fully faithful. Consider two objects $M_i=(\O_0^{\oplus n_i},A_i)$ of $\qdm/\O_0$ with $A_i\in \GL_{n_i}(\O_0)$ and $i=1,2$. We must show that the map
\[G_0\colon \Hom(M_1,M_2)\to \Hom(G_0(M_1),G_0(M_2))\]
is an isomorphism. The two sides are given by the spaces of $n_2\times n_1$ matrices with values in $\O_0$ and $K_0$ respectively, satisfying $P(z)\cdot A_1(z)=A_2(z)\cdot P(qz)$. The map $G_0$ is induced by the inclusion $\O_0\subset K_0$ and is clearly injective. To prove that it is surjective consider such a matrix $P$  with values in $K_0$. The entries are meromorphic on the disc  $\{z\in \bC:0<|z|<|q|^{-k}\}$ for some $k\ll 0$ with poles only at $0$. Repeatedly applying the relation $P(z)=A_2(z)\cdot P(qz)\cdot A_1^{-1}(z)$ shows that in fact the entries lie in $\O_0$.

To prove that $G_0$ is essentially surjective take an object $(K_0^{\oplus n},A)$ of $\qdm/K_0$ with $A\in \GL_n(K_0)$. By \eqref{back} it is enough to find a matrix $S\in \GL_n(K_0)$ such that
\begin{equation}
\label{gauge}B(z):=S(z)\cdot A(z)\cdot S(qz)^{-1}\end{equation}
lies in $\GL_n(\O_0)$, since $S$ then defines an isomorphism from $(K_0^{\oplus n},A)$ to $G_0(\O_0^{\oplus n},B)$.

Choose $r>0$ such that the entries of $A$ and $A^{-1}$ are holomorphic on the punctured disc $D^*=\{z\in \bC:0<|z|<r\}$. Set $D_k^*=q^{-k}\cdot D^*$ for $k\geq 0$, and $D_0=D_0^*\cup\{0\}$. Since $|q|<1$ we have $D_0^*\subset D_1^*\subset \cdots$ and $\bigcup_{k} D_k^*=\bC^*$. We define a sheaf $\cV$ on $\bC$ as follows. A section of $\cV$ over an open subset $U\subset \bC$ is a sequence $s=(s_k)_{k\geq 0}$ of holomorphic maps
\[s_0\colon U\cap D_0\to \bC^n, \qquad s_k\colon U\cap D_k^*\to \bC^n \quad (k\geq 1),\]
satisfying the relations
\[s_k(z)=A(q^k z)\cdot s_{k+1}(z), \qquad z\in U\cap D_k^*, \quad k\geq 0.\]
Since $A(q^kz)$ is invertible for $z\in D_k^*$, each of the maps $s_k|_{U\cap D_k^*}$ and $s_{k+1}|_{U\cap D_k^*}$ determines the other. It follows that if $U\subset D_0$ then $s\mapsto s_0$ identifies $\cV(U)$ with the space of holomorphic maps $U\to \bC^n$, and similarly for $s\mapsto s_k$ if $U\subset D_k^*$ with $k\geq 1$. Thus $\cV$ is the sheaf of sections of a holomorphic vector bundle of rank $n$ on $\bC$, equipped with a trivialisation over $D_0$.

For any open subset $U\subset \bC^*$ there is a bijection $\Phi\colon \cV(q\cdot U)\to \cV(U)$ defined by
\[(\Phi s)_k(z)=A(q^k z)\cdot s_k(qz), \qquad (\Phi^{-1} t)_k(z)=t_{k+1}(q^{-1}z),\]
which satisfies $\Phi(f\cdot s)=m_q^*(f)\cdot \Phi(s)$ for holomorphic functions $f$ on $q\cdot U$.

Every holomorphic vector bundle on a non-compact Riemann surface is trivial \cite[Section 30]{forster}. We can therefore choose sections $\sigma_1,\dots,\sigma_n\in \cV(\bC)$ which form a basis of every fibre. Let $T_0$ be the matrix-valued function on $D_0$ whose columns are the maps $(\sigma_j)_0$. Then $T_0$ is holomorphic and invertible at every point of $D_0$. Since the $\sigma_j$ restrict to a basis of the free $\Oc$-module $\cV(\bC^*)$, there is a matrix $B\in \GL_n(\Oc)$ such that $\Phi(\sigma_j)=\sum_i B_{ij}\cdot \sigma_i$. Taking components with $k=0$ gives
\[A(z)\cdot T_0(qz)=T_0(z)\cdot B(z), \qquad z\in D^*.\]
Thus \eqref{gauge} holds with $S=T_0^{-1}\in \GL_n(K_0)$. Finally, since $A^{\pm 1}$ is meromorphic at $z=0$ and $S^{\pm 1}$ is holomorphic there, the matrices $B^{\pm 1}$ are meromorphic at $z=0$, and hence $B\in \GL_n(\O_0)$.
\end{proof}

\section{Ascending filtrations in the abstract}
\label{abstractsec}

The aim of this section is to give a criterion for a functor between categories of ascending filtrations to be an equivalence. We found it clearest to establish this in an abstract setting before applying it to $q$-difference modules in the next section.

\subsection{Categories of ascending filtrations}
\label{sec}

Suppose $\cA$ is an abelian category.

\begin{definition}
\label{purity}
A \emph{purity structure} on $\cA$ is a collection of full subcategories $\cA_\mu\subset \cA$ indexed by $\mu\in \bQ$ satisfying the following conditions:
\begin{itemize}
\item[(i)] each $\cA_\mu$ is closed under kernels, cokernels and extensions in $\cA$;
\item[(ii)] if $M_i\in \cA_{\mu_i}$ with $\mu_1<\mu_2$ then
\begin{equation}
\label{assump}\Hom_\cA(M_2,M_1)=0.\end{equation}
\end{itemize}
\end{definition}

We call the objects of $\cA_\mu$ pure of slope $\mu$. Condition (i) implies that $0\in \cA_\mu$, and that each $\cA_\mu$ is an abelian subcategory of $\cA$. Given a purity structure on $\cA$ we define the associated category $\cA^+$ of ascending filtrations as follows.
The objects $F^\bullet M\in \cA^+$ are objects $M\in \cA$ equipped with a collection of subobjects $F^{\leq \mu} M\subset M$ indexed by $\mu\in \bQ$, which is increasing, in the sense that $F^{\leq \lambda}M\subset F^{\leq \mu}M$ for $\lambda\leq \mu$, and finite, in the sense that there are rational numbers $\mu_1<\cdots<\mu_k$ with
\[F^{\leq \mu}M=0 \text{ for }\mu<\mu_1, \qquad F^{\leq \mu}M=F^{\leq \mu_i}M \text{ for }\mu_i\leq \mu<\mu_{i+1}, \qquad F^{\leq \mu}M=M\text{ for }\mu\geq \mu_k,\]
and such that $F^{\leq \mu} M/F^{<\mu} M\in \cA_\mu$ for all $\mu\in \bQ$, where $F^{<\mu}M:=F^{\leq \lambda}M$ for any $\lambda<\mu$ sufficiently close to $\mu$. Given two such objects $F^\bullet M_i\in \cA^+$ a morphism $f\colon F^\bullet M_1\to F^\bullet M_2$  is a morphism $f\colon M_1\to M_2$ in $\cA$ such that $f(F^{\leq \mu}M_1)\subset F^{\leq \mu}M_2$ for all $\mu\in \bQ$. There is an obvious forgetful functor $\forg\colon \cA^+\to \cA$
which sends an object $F^\bullet M$ to the total object $M$.

\begin{lemma}
\label{strict}
Suppose  $f\colon F^\bullet M_1\to F^\bullet M_2$ is a morphism in $\cA^+$. Then
\begin{equation}
\label{condition}f(F^{\leq \mu} M_1)=f(M_1)\cap F^{\leq \mu} M_2,\qquad \forall\mu\in \bQ.\end{equation}
\end{lemma}

\begin{proof}
Compare \cite[Lemma 4.13]{HKS}. The inclusion $\subset$ holds by the definition of a morphism in $\cA^+$, so we must prove the reverse inclusion. We use the notation $\operatorname{gr}_\lambda M=F^{\leq \lambda}M/F^{<\lambda}M$, and argue with elements, as we may by the Freyd-Mitchell embedding theorem. For $\lambda\in \bQ$ consider the statement
\begin{equation}
\label{slambda}f(F^{\leq \min(\lambda,\mu)}M_1)=f(F^{\leq \lambda}M_1)\cap F^{\leq \mu}M_2, \qquad \forall \mu\in \bQ.\end{equation}
The inclusion $\subset$ always holds, since $f$ preserves the filtrations, so the content of \eqref{slambda} is the reverse inclusion. It holds trivially for $\lambda\ll 0$, and for $\lambda\gg 0$ it is the statement of the Lemma. Since the filtration on $M_1$ is finite, it is enough to prove \eqref{slambda} for a given $\lambda$ under the assumption that it holds for all smaller values of $\lambda$. Since $F^{<\lambda}M_1=F^{\leq \lambda'}M_1$ for some $\lambda'<\lambda$, this assumption gives
\begin{equation}
\label{slambda2}f(F^{\leq \nu}M_1)=f(F^{< \lambda}M_1)\cap F^{\leq \nu}M_2, \qquad \forall \nu<\lambda.\end{equation}

If $\mu\geq \lambda$ both sides of \eqref{slambda} are equal to $f(F^{\leq \lambda}M_1)$, so we can assume $\mu<\lambda$. Consider the quotient $Q=F^{<\lambda}M_2/f(F^{<\lambda}M_1)$, and for $\nu<\lambda$ let $Q^{\leq \nu}\subset Q$ be the image of $F^{\leq \nu}M_2$. This defines a finite filtration of $Q$, and \eqref{slambda2} shows that
\[Q^{\leq \nu}/Q^{<\nu}\isom F^{\leq \nu}M_2/\big(F^{<\nu}M_2+f(F^{\leq \nu}M_1)\big)=\coker\big(\operatorname{gr}_\nu(f)\colon \operatorname{gr}_\nu M_1\to \operatorname{gr}_\nu M_2\big),\]
which lies in $\cA_\nu$. Now let $K$ be the kernel of $\operatorname{gr}_\lambda(f)\colon \operatorname{gr}_\lambda M_1\to \operatorname{gr}_\lambda M_2$, which lies in $\cA_\lambda$. By \eqref{assump} there are no nonzero morphisms from $K$ to an object of $\cA_\nu$ with $\nu<\lambda$, and hence $\Hom_\cA(K,Q)=0$.

Take $x\in F^{\leq \lambda}M_1$ with $f(x)\in F^{\leq \mu}M_2$. Since $\mu<\lambda$ we have $f(x)\in F^{<\lambda}M_2$, so the class of $x$ in $\operatorname{gr}_\lambda M_1$ lies in $K$. The assignment $x\mapsto f(x)$ induces a morphism $K\to Q$, which must vanish. Thus $f(x)\in f(F^{<\lambda}M_1)\cap F^{\leq \mu}M_2$, and by \eqref{slambda2} this is $f(F^{\leq \mu}M_1)$, which proves \eqref{slambda}.
\end{proof}

\begin{lemma}
The category $\cA^+$ is an abelian category.
\end{lemma}

\begin{proof}
We refer to \cite[Section 1.1]{del} for basic properties of filtered objects. See also \cite[Prop. 4.12]{HKS}.
We can consider $\cA^+$ as a full subcategory of the category $\Filt(\cA)$ of $\bQ$-filtered objects and filtration-preserving maps. This category 
 has kernels and cokernels, and a map $f$ in $\Filt(\cA)$ is called strict if the canonical map $\coker(\ker(f))\to \ker(\coker(f))$ is an isomorphism. This is equivalent  to the condition \eqref{condition}, which by Lemma \ref{strict} is therefore automatic for ascending filtrations. Exact sequences of strict morphisms in $\Filt(\cA)$ induce exact sequences on the graded pieces, so since the categories $\cA_\mu\subset \cA$ are closed under kernels and cokernels, it follows that the subcategory $\cA^+$ is also closed under kernels and cokernels, and is therefore an abelian category.  
\end{proof}

\subsection{Comparison Lemma}
\label{comparesec}

Given a pure object $S\in \cA_\mu$ we can consider it as an object $S^+\in \cA^+$ by equipping it with the trivial filtration
\begin{equation}
\label{this}F^{\leq \lambda} S=\begin{cases} S &\text{if $\lambda\geq \mu$,} \\0 &\text{if $\lambda<\mu$.}\end{cases}\end{equation}
If $S$ is simple\footnote{An object in an abelian category is \emph{simple} if it is nonzero and has no nonzero proper subobjects.} as an object of the abelian category $\cA_\mu$ then  so is $S^+$ as an object of $\cA^+$. Note that $S$ need not be simple as an object of $\cA$. For example, in Section \ref{ascsec} below we introduce a purity structure on the category of coherent sheaves on $C_q$, and the simple objects of $\cA_\mu$ are then the stable bundles of slope $\mu$, which are not simple as coherent sheaves.
We claim that all simple objects in $\cA^+$ arise in this way.

Indeed, given an object  $F^\bullet M\in \cA^+$, for any $\lambda\in \bQ$ the subobject $N=F^{\leq \lambda} M\subset M$ inherits a  filtration from that of $M$, and therefore defines a subobject $F^\bullet N\subset F^\bullet M$. It follows that any simple object $F^\bullet M\in \cA^+$ is of the form  $S^+$ for some pure object $S\in \cA_\mu$. It is then clear that   $S$ must be simple in $\cA_\mu$ since if $T$ is a proper subobject of $S$ in $\cA_\mu$, then $T^+$ is a proper subobject of $S^+$ in $\cA^+$.

The following result allows us to compare Hom and Ext groups between simple objects in the two categories $\cA$ and $\cA^+$.

\begin{lemma}
\label{gocompare}
Consider two pure objects $S_i\in \cA$ with slopes $\mu_i\in \bQ$.
Then for $p\in \{0,1\}$
\begin{equation}
\label{sfilt}\Ext^p_{\cA^+}(S^+_1,S^+_2)
=\begin{cases}\Ext^p_\cA(S_1,S_2) &\text{ if } \mu_1\geq \mu_2,\\
0 &\text{ if }\mu_1< \mu_2.\end{cases}\end{equation}
\end{lemma}

\begin{proof}
Let us begin with the case $p=0$ and recall that $\Ext^0$ is just $\Hom$. If $\mu_1>\mu_2$ then $\Hom_{\cA}(S_1,S_2)=0$ by the assumption \eqref{assump}, and so also $\Hom_{\cA^+}(S_1^+,S_2^+)=0$. If $\mu_1=\mu_2$ then any map $S_1\to S_2$ in $\cA$ has to preserve the filtrations \eqref{this} so defines a map $S_1^+\to S_2^+$ in $\cA^+$.     Suppose then that $\mu_1<\mu_2$ and let $f\colon S_1^+\to S_2^+$ be a morphism  in $\cA^+$. Then since $f$ preserves the filtrations we have $f(S_1)=f(F^{\leq \mu_1} S_1)\subset F^{\leq \mu_1} S_2 =0$, so $f=0$. 

Consider now the case $p=1$. 
An extension in the category $\cA^+$ is a short exact sequence
\begin{equation}
\label{sq}0\lra S_2\lRa{\alpha} E\lRa{\beta} S_1\lra 0\end{equation}
in $\cA$ together with an ascending filtration $F^\bullet E$ such that $\alpha$ and $\beta$ become maps of ascending filtrations. Applying Lemma \ref{strict} to $\alpha$ and $\beta$ gives
 \[F^{\leq \mu}E \cap S_2=F^{\leq \mu} S_2=\begin{cases}S_2 &\text{ if } \mu\geq \mu_2 \\0 & \text{ if } \mu< \mu_2\end{cases}, \qquad \beta(F^{\leq \mu}E) =F^{\leq \mu} S_1=\begin{cases}S_1 &\text{ if } \mu\geq \mu_1 \\0 & \text{ if } \mu< \mu_1\end{cases}.\]
 
 If $\mu_1\geq \mu_2$ this implies
 \[F^{\leq \mu}E=\begin{cases} E &\text{ if }\mu\geq \mu_1 \\
 S_2 &\text{ if } \mu_1>\mu\geq \mu_2 \\
 0 &\text{ if }  \mu_2>\mu\end{cases},\]
 and thus the filtration on $E$ is completely determined by the exact sequence \eqref{sq}. Conversely, for any extension \eqref{sq} in $\cA$ this formula defines an object of $\cA^+$: when $\mu_1>\mu_2$ the graded pieces are $S_2$ and $S_1$, and when $\mu_1=\mu_2$ the only graded piece is $E$, which lies in $\cA_{\mu_1}$ because this subcategory is closed under extensions. Since any morphism of extensions in $\cA$ preserves these filtrations we conclude that $\Ext^1_{\cA^+}(S_1^+,S_2^+)=\Ext^1_\cA(S_1,S_2)$.

 If $\mu_1<\mu_2$ the subobject $T=F^{\leq \mu_1} E$ satisfies $T\cap S_2=0$ and $\beta(T)=S_1$ and therefore  splits the sequence \eqref{sq}. Moreover $T\subset F^{\leq \mu}E$ for all $\mu\geq \mu_1$, so the inverse of the isomorphism $\beta|_T\colon T\to S_1$ defines a morphism $S_1^+\to F^\bullet E$ in $\cA^+$ which splits the extension in $\cA^+$. Thus the extension group in $\cA^+$ is zero in this case.
\end{proof}

\subsection{Equivalence criterion}
Let $\cA$ be an abelian category. Recall that $\cA$ is said to be of \emph{finite length} if every object has  a finite filtration whose factors are simple.

Suppose now that we have two abelian categories $\cA,\cB$ with purity structures as above, and an exact functor $F\colon \cA\to \cB$. 

\begin{thm}
\label{abs}
Suppose the following three conditions hold:
\begin{itemize}
\item[(i)] the categories $\cA^+$ and $\cB^+$ are of finite length and $\cA^+$ has global dimension $\leq 1$,
\item[(ii)] $F$  restricts to give equivalences of categories $F\colon \cA_\mu\to \cB_\mu$ for all $\mu\in \bQ$, 
\item[(iii)]for all $M_i\in \cA_{\mu_i}$ with $\mu_1> \mu_2$ the functor   $F$ induces isomorphisms
\[F\colon \Ext_\cA^1(M_1,M_2)\to \Ext_\cB^1(F(M_1),F(M_2)).\]
\end{itemize}
Then the induced functor $F^+\colon \cA^+\to \cB^+$ is an equivalence of categories.
\end{thm}

\begin{proof}
Since $F$ is exact and takes $\cA_\mu$ into $\cB_\mu$ it induces an exact functor $F^+\colon \cA^+\to \cB^+$. By the discussion of Section \ref{comparesec} the simple objects of $\cB^+$ are of the form $S^+$ with $S$ a simple object of some $\cB_\mu$, so by assumption (ii) they lie in the essential image of $F^+$.

Consider two pure objects $S_i\in \cA$ with slopes $\mu_i\in \bQ$.
We claim that the map
\[F\colon \Ext^p_{\cA^+}(S^+_1,S^+_2)\to \Ext^p_{\cB^+}(F^+(S_1^+),F^+(S_2^+)),\]
is an isomorphism for $p=0,1$. 
When $\mu_1<\mu_2$ this follows from Lemma \ref{gocompare}. If $\mu_1=\mu_2$ it follows from assumption (ii) since, by Lemma \ref{gocompare} and the assumption that the subcategories of pure objects are closed under extensions, the groups in question can be computed inside the categories $\cA_\mu$ and $\cB_\mu$. If $\mu_1>\mu_2$ then when $p=0$ both groups are 0 by the assumption \eqref{assump}, and when $p=1$ the claim is assumption  (iii), by Lemma \ref{gocompare}. 

The result now follows from the next Lemma  applied to $F^+\colon \cA^+\to \cB^+$. 
\end{proof}

\begin{lemma}Suppose $F\colon \cC\to \cD$ is an exact functor between finite length abelian categories. Suppose that
\begin{itemize}
\item[(i)] the category $\cC$ has global dimension $\leq 1$, 
\item[(ii)] every simple object of $\cD$ lies in the essential image of $F$,
\item[(iii)] for all simple objects $S_1,S_2\in \cC$ the induced maps
\[F\colon \Ext^p_\cC(S_1,S_2)\to \Ext^p_{\cD}(F(S_1),F(S_2)),\]
are isomorphisms for $p=0,1$.
\end{itemize}
Then $F$ is an equivalence.
\end{lemma}

\begin{proof}
We first claim that for all objects $C_1,C_2\in \cC$ the induced maps
\begin{equation}
\label{maps}F\colon \Ext^p_\cC(C_1,C_2)\to \Ext^p_{\cD}(F(C_1),F(C_2)),\end{equation}
are isomorphisms for $p=0,1$. We first consider the case when $C_1=S_1$ is simple and use induction on the length of $C_2$. Writing a short exact sequence
\[0\lra C'_2\lra C_2\lra C''_2\lra 0\]
we can apply the functor $\Hom_{\cC}(C_1,-)$ to obtain a long exact sequence, and then apply the functor $F$ to get a diagram 
\begin{equation*}\adjustbox{scale=.75,center}{
\begin{tikzcd}
0 \ar[r] & \Hom_\cC(C_1,C_2')\ar[r]\ar[d,"F"] & \Hom_\cC(C_1,C_2)\ar[r]\ar[d,"F"]& \Hom_\cC(C_1,C_2'')\ar[r]\ar[d,"F"] & \Ext^1_\cC(C_1,C'_2)\ar[r]\ar[d,"F"] & \cdots  \\
0 \ar[r] & \Hom_{\cD}(F(C_1),F(C'_2))\ar[r] & \Hom_{\cD}(F(C_1),F(C_2))\ar[r]& \Hom_\cD(F(C_1),F(C_2''))\ar[r] & \Ext^1_\cD(F(C_1),F(C'_2))\ar[r] & \cdots
\end{tikzcd}}
\end{equation*}
in which the rows are exact. By assumption (i) the $\Ext^p$ groups in the top row vanish for $p>1$. Applying the 5-Lemma and the induction hypothesis establishes that the maps \eqref{maps} are isomorphisms for $p=0,1$. Now we consider the case when $C_1,C_2$ are arbitrary and do a similar induction on the length of $C_1$.

We have now shown that $F$ is fully faithful. To  show that it  is an equivalence we must show  that for every object $D\in \cD$ there is an object  $C\in \cC$ such that $F(C)\isom D$. When $D$ is simple this follows from assumption (ii). For the general case we apply induction on the length of $D$. 
Splitting  $D$ as a short exact sequence 
\begin{equation}
\label{ses2}0\lra D'\lra D\lra D''\lra 0\end{equation}
we can assume by induction that there are objects $C',C''\in \cC$ such that $D'= F(C')$ and $D''= F(C'')$. Since the maps \eqref{maps} with $p=1$ are surjective, the extension class in $\Ext^1_{\cD}(D'',D')$ defining \eqref{ses2} is the image of a class in $\Ext^1_{\cC}(C'',C')$ and the claim follows.
\end{proof}

\section{Proof of main result}
\label{proofsec}

We can now give the proof of the Riemann-Hilbert correspondence for $q$-difference connections.

\subsection{Pure objects}
\label{puresec}

In each of the categories $\qdm/R$ there is a notion of pure objects.

\begin{defn}
\label{puredef}
\begin{itemize}
\item[(i)] An object $M\in \qdm/K_0$ is pure of slope $\mu$ if its Newton polygon has the single slope $\mu$.\footnote{We use the conventions of \cite[Section 1.3]{vdP}, so that the rank one module with $\Phi(e)=z^k\cdot e$ is pure of slope $k$.} An object $M\in \qdm/\O_0$ is pure of slope $\mu$ if the object $G_0(M)\in \qdm/K_0$ is pure of slope $\mu$.

\item[(ii)] An object $M$ of $\qdm/K_\infty$ or $\qdm/\O_\infty$ is pure of slope $\mu$ if the object $\iota(M)$ of $\qdm/K_0$ or $\qdm/\O_0$ defined in Remark \ref{iotarem} is pure of slope $\mu$.

\item[(iii)] An object $M\in \qdm/\bC[z^\pm]$ is pure of slope $\mu$ if the objects $U_0(M)$ and $U_\infty(M)$
are both pure of slope $\mu$.

\item[(iv)] An object $M\in \qdm/\Oc$ is pure of slope $\mu$ if under the equivalence \eqref{ellcurve2} it corresponds to a semistable vector bundle of slope $\mu$.
\end{itemize}
\end{defn}

In each case we also regard the zero object as pure of slope $\mu$ for every $\mu\in \bQ$, and we denote by $(\qdm/R)_\mu\subset \qdm/R$ the full subcategory of pure objects of slope $\mu$.

Recall the equivalences $\iota$ of Remark \ref{iotarem}. By the definition of purity over $\O_\infty$ and $K_\infty$, together with the isomorphisms \eqref{iota}, they preserve pure objects and their slopes in the categories $\qdm/\bC[z^\pm]$, $\qdm/\O_0$, $\qdm/\O_\infty$, $\qdm/K_0$ and $\qdm/K_\infty$. The same is true in $\qdm/\Oc$, because pullback along an automorphism of $C_q$ preserves semistable bundles and their slopes. It follows that every statement below concerning $\O_0$, $U_0$ and $V_0$ has an analogue for $\O_\infty$, $U_\infty$ and $V_\infty$, obtained by applying $\iota$.

  \begin{prop}
  \label{a}
   The functors $U_0,V_0$ induce equivalences of categories
\begin{equation}
\label{pure_restrict}(\qdm/\bC[z^{\pm }])_\mu\to  (\qdm/\O_0)_\mu\to (\qdm/\Oc)_\mu\end{equation}
\end{prop}

\begin{proof}
By Lemma \ref{equiv} and the definition of purity, the functor $G_0$ identifies $(\qdm/\O_0)_\mu$ with the category $(\qdm/K_0)_\mu$ of pure modules of slope $\mu$ over $K_0$ studied in \cite[Section 1.4]{vdP}. The pure global modules of \cite[Section 4]{vdP} are precisely the pure objects of $\qdm/\bC[z^\pm]$ in the sense of Definition \ref{puredef}. Note that in \cite{vdP} slopes at $\infty$ are defined using the action of $\Phi$ rather than $\Phi^{-1}$, which changes their sign \cite[Remarque 3.1.3]{sauloy}: a pure global module of slope $\mu$ in \cite{vdP} has slope $-\mu$ at $\infty$. By \cite[Theorem 4.3]{vdP}, base-change to $K_0$ is an equivalence between the category of objects of $\qdm/\bC[z^\pm]$ equipped with an ascending filtration with pure factors and the category $\qdm/K_0$, and it takes the given filtration to the canonical slope filtration. Restricting to objects whose filtration has a single step, we conclude that $U_0$ restricts to an equivalence $(\qdm/\bC[z^\pm])_\mu\to (\qdm/\O_0)_\mu$.

Write $\mu=t/n$ with $n\geq 1$ and $\gcd(t,n)=1$, and consider the operator $\Psi=z^{-t}\cdot \Phi^n$. Any morphism of $q$-difference modules commutes with $\Psi$. We call an element $m$ of a $q$-difference module $\Psi$-finite if the elements $\Psi^s(m)$ with $s\geq 0$ span a finite-dimensional complex vector space.

Next take objects $N_1,N_2\in (\qdm/\bC[z^\pm])_\mu$. The computation in the proof of \cite[Theorem 2.3]{vdP} shows that if $N$ is indecomposable and pure of slope $\mu$, then the subset $N\subset \Oc\tensor N$ consists precisely of the $\Psi$-finite elements. Every pure object is a direct sum of indecomposable objects, and these are pure of the same slope by Lemma \ref{abab} below, whose proof does not depend on the present result. Hence the same is true for an arbitrary $N\in (\qdm/\bC[z^\pm])_\mu$. It follows that any morphism $\Oc\tensor N_1\to \Oc\tensor N_2$ in $\qdm/\Oc$ restricts to a morphism $N_1\to N_2$, and hence that $V_0\circ U_0$ is fully faithful on pure objects of slope $\mu$. By the first part the same is true of $V_0$.

It remains to identify the essential image. By \cite[Theorem 2.3]{vdP} the composite of $V_0\circ U_0$ with the inverse of \eqref{ellcurve2} induces a bijection between isomorphism classes of indecomposable pure objects of $\qdm/\bC[z^\pm]$ and isomorphism classes of indecomposable vector bundles on $C_q$, and takes objects of slope $\mu$ to bundles of slope $\mu$. By Atiyah's classification \cite{atiyah} every indecomposable vector bundle on $C_q$ is semistable. Since each summand of a semistable bundle is both a subbundle and a quotient, a vector bundle on $C_q$ is semistable of slope $\mu$ precisely if it is a direct sum of indecomposable bundles of slope $\mu$. Thus $V_0\circ U_0$ takes pure objects of slope $\mu$ to pure objects of slope $\mu$, and every pure object of $\qdm/\Oc$ of slope $\mu$ arises in this way.
\end{proof}

\begin{lemma}\label{abab} Let $R$ be one of the algebras $\bC[z^\pm]$, $\O_0$ or $\O_\infty$. Then for each $\mu\in \bQ$ the full subcategory $(\qdm/R)_\mu\subset \qdm/R$ of pure objects of slope $\mu$ is a Serre subcategory: it is closed under subobjects, quotients and extensions. In particular it is an abelian category, and kernels and cokernels in $(\qdm/R)_\mu$ coincide with those in $\qdm/R$.
\end{lemma}

\begin{proof}
Consider first $R=\O_0$. By Lemmas \ref{abelian} and \ref{equiv} the base-change $G_0\colon \qdm/\O_0\to \qdm/K_0$ is an exact equivalence of abelian categories, and by definition an object $M$ is pure of slope $\mu$ precisely if $G_0(M)$ is. So we may work in $\qdm/K_0$. There the Newton polygon is additive in short exact sequences \cite[Th{\'e}or{\`e}me 2.3.1]{sauloy}, so if two terms of a short exact sequence have $\mu$ as their only slope then so does the third \cite[Corollaire 2.3.4]{sauloy}. This gives the claim. Note that Sauloy assumes $|q|>1$; replacing $\Phi$ by $\Phi^{-1}$ exchanges $q$ and $q^{-1}$ and negates all slopes, so does not affect purity. The case $R=\O_\infty$ follows by applying the equivalence $\iota$.

Next let $R=\bC[z^\pm]$, and let $M'\subset M$ be a subobject in $\qdm/\bC[z^\pm]$ of a pure object $M$ of slope $\mu$. Since $U_0$ is exact, $U_0(M')$ is a subobject of $U_0(M)$, which is pure of slope $\mu$ in $\qdm/\O_0$. Hence $U_0(M')$ is pure of slope $\mu$ by the first case, and similarly for $U_\infty(M')$. Thus $M'$ is pure of slope $\mu$ by definition. The same argument applies to quotients and extensions.
\end{proof}

The case $R=\Oc$ is different, since the category $\vect(C_q)$ is not abelian, and a subsheaf of a semistable bundle need not be semistable. The following weaker statement is standard; we include the argument for completeness.

\begin{lemma}\label{ssab}
For each $\mu\in \bQ$ the full subcategory of $\Coh(C_q)$ consisting of the zero sheaf and the semistable vector bundles of slope $\mu$ is closed under kernels, cokernels and extensions. In particular it is an abelian category, and kernels and cokernels in it coincide with those in $\Coh(C_q)$.
\end{lemma}

\begin{proof}
Let $f\colon E_1\to E_2$ be a nonzero map of semistable bundles of slope $\mu$ on $C_q$, with image $I\subset E_2$. Since $I$ is a quotient of $E_1$ and a subsheaf of $E_2$ we have $\mu\leq\mu(I)\leq\mu$, so $\mu(I)=\mu$. By additivity of rank and degree, $\ker(f)$ and $\coker(f)$ are either zero or have slope $\mu$. Any subsheaf of $\ker(f)$ is a subsheaf of $E_1$, so has slope $\leq\mu$, and hence $\ker(f)$ is semistable. Any quotient of $\coker(f)$ is a quotient of $E_2$, so has slope $\geq\mu$. In particular $\coker(f)$ is torsion-free, since otherwise its torsion-free quotient would have slope $<\mu$; and it is then semistable. That an extension of semistable bundles of slope $\mu$ is again semistable of slope $\mu$ is standard.
\end{proof}

\begin{lemma}
\label{easy}
Take $\mu_1>\mu_2$ and suppose given pure objects $S_i\in (\qdm/\bC[z^{\pm }])_{\mu_i}$. Then 
\begin{equation}
\label{hom_groups}\Hom(S_1,S_2)=\Hom(U_0(S_1),U_0(S_2))=\Hom(V_0(U_0(S_1)),V_0(U_0(S_2)))=0.\end{equation}
\end{lemma}

\begin{proof}
Note that the base-change functors $U_0,V_0$ are faithful, so it is enough to show the last group vanishes. But, by Prop. \ref{a}, under the equivalence \eqref{ellcurve2} the objects  $T_i:=V_0(U_0(S_i))$ correspond to  semistable bundles of slope $\mu_i$. Since $\mu_1>\mu_2$ this implies that $\Hom(T_1,T_2)=0$.
\end{proof}

By Prop. \ref{a} every pure object of $\qdm/\O_0$ is of the form $U_0(S)$ with $S\in \qdm/\bC[z^\pm]$ pure of the same slope, so Lemma \ref{easy} also shows that there are no nonzero morphisms in $\qdm/\O_0$ from a pure object to a pure object of strictly smaller slope. The same holds in $\qdm/\O_\infty$.

\begin{prop}
\label{b}
Take $\mu_1>\mu_2$ and suppose given pure objects $S_i\in (\qdm/\bC[z^{\pm }])_{\mu_i}$. Then
\begin{equation}
\label{ext_groups}\Ext^1(S_1,S_2)=\Ext^1(U_0(S_1),U_0(S_2))=\Ext^1(V_0(U_0(S_1)),V_0(U_0(S_2))).\end{equation}
\end{prop}

\begin{proof}
Set $P=S_1^\vee\tensor S_2\in \qdm/\bC[z^\pm]$. By Lemma \ref{exts}, and the fact that base-change commutes with tensor products and duals, the three groups in \eqref{ext_groups} are
\[H^1(P), \qquad H^1(\O_0\tensor P), \qquad H^1(\Oc\tensor P),\]
and the maps between them are induced by the inclusions $P\subset \O_0\tensor P\subset \Oc\tensor P$. The object $P$ is pure of slope $\lambda=\mu_2-\mu_1<0$: this follows by applying \cite[Corollaire 2.3.4]{sauloy} to $U_0(P)$ and $\iota(U_\infty(P))$. Thus $M=K_0\tensor P$ is a pure module of negative slope over $K_0$, and $P$ coincides with the associated global module $M_{\rm global}\subset M$ of \cite[Definition 1.8]{vdP}, by \cite[Lemma 4.2(2) and Observation 4.5(3)]{vdP}. Then \cite[Theorem 2.5]{vdP} states that the maps
\[H^1(P)\lra H^1(\Oc\tensor P), \qquad H^1(P)\lra H^1(K_0\tensor P)\]
are isomorphisms. The second of these factors via $H^1(\O_0\tensor P)$, and the map $H^1(\O_0\tensor P)\to H^1(K_0\tensor P)$ is an isomorphism, because $G_0$ is an equivalence of abelian categories and by Lemmas \ref{abelian} and \ref{exts} these spaces are the groups $\Ext^1$ from the unit object computed in $\qdm/\O_0$ and $\qdm/K_0$ respectively. It follows that $H^1(P)\to H^1(\O_0\tensor P)$ is an isomorphism, and hence so is $H^1(\O_0\tensor P)\to H^1(\Oc\tensor P)$.
\end{proof}

\subsection{Ascending filtrations}
\label{ascsec}

The categories $\qdm/\bC[z^\pm]$, $\qdm/\O_0$ and $\qdm/\O_\infty$ are abelian by Lemma \ref{abelian}. Using Lemmas \ref{abab} and \ref{easy} we see that the subcategories of pure objects define purity structures on them in the sense of Definition \ref{purity}. In the case of the category $\qdm/\Oc$ we can use the equivalence of Prop. \ref{ellcurve} and the embedding $\vect(C_q)\subset \Coh(C_q)$. Thus we consider the purity structure on the abelian category $\Coh(C_q)$ whose pure objects of slope $\mu$ are the semistable vector bundles of slope $\mu$, together with the zero object. Condition (i) of Definition \ref{purity} is Lemma \ref{ssab}, and condition (ii) is the standard fact that there are no nonzero maps from a semistable bundle to a semistable bundle of strictly smaller slope. The objects of the resulting category, which we denote $(\qdm/\Oc)^+$, are vector bundles on $C_q$ equipped with an ascending filtration by subbundles, whose factors are semistable of strictly increasing slope.

\begin{thm}
\label{above}
The forgetful functors \begin{equation}
\label{forget}
 (\qdm/\O_0)^+\to \qdm/\O_0, \qquad (\qdm/\bC[z^\pm])^+\to \qdm/\bC[z^\pm]
\end{equation}
are fully faithful. 
The first one is an equivalence.
\end{thm}

\begin{proof}
Let us consider the functor $\forg\colon (\qdm/\O_0)^+\to \qdm/\O_0$.
Using Lemma \ref{equiv} we can replace $\O_0$ by $K_0$ throughout. 
The forgetful functor is faithful by definition. To  show that it is full we must show  that if $M_1,M_2\in \qdm/K_0$ have ascending filtrations then any map $f\colon M_1\to M_2$ respects these filtrations. By the uniqueness statement of \cite[Th{\'e}or{\`e}me 3.1.6]{sauloy} an object $M\in \qdm/K_0$ has at most one ascending filtration, namely its canonical filtration by slopes, and \cite[Proposition 3.2.2]{sauloy} states that every morphism respects the canonical filtrations.
Secondly we must show that the forgetful functor is essentially surjective, which is the statement that every $M\in \qdm/K_0$ has an ascending filtration.
This is the existence statement of \cite[Th{\'e}or{\`e}me 3.1.6]{sauloy}. Note that Sauloy takes $|q|>1$ and obtains a filtration in which the submodule has the largest slope. Replacing $\Phi$ by $\Phi^{-1}$ exchanges $q$ and $q^{-1}$ and negates all slopes, and so gives the ascending filtration used here; compare \cite[Section 1.3]{vdP} and \cite[Remarque 3.1.3]{sauloy}.

Consider now the functor $(\qdm/\bC[z^\pm])^+\to \qdm/\bC[z^\pm]$. We must just prove  that it is full, i.e.  that if $M_1,M_2\in \qdm/\bC[z^\pm]$ have ascending filtrations then any map $f\colon M_1\to M_2$ respects these filtrations.  For $\mu\in \bQ$ denote by $f_\mu$  the composition
\[F^{\leq \mu} M_1\into M_1\lRa{f} M_2\onto M_2/ F^{\leq \mu}M_2.\]
The statement that $f$ preserves the filtrations is the statement that $f_\mu=0$ for all $\mu\in \bQ$. Since $U_0$ is exact, the submodules $U_0(F^{\leq \mu}M_i)\subset U_0(M_i)$ form a filtration of $U_0(M_i)$ whose factors are the objects $U_0(F^{\leq \mu}M_i/F^{<\mu}M_i)$. These are pure of slope $\mu$ by the definition of purity in $\qdm/\bC[z^\pm]$. Thus $U_0$ takes the given ascending filtration of $M_i$ to an ascending filtration of $U_0(M_i)$. By the first part of the proof, the morphism $U_0(f)$ preserves these filtrations, which is the statement that $U_0(f_\mu)=0$ for all $\mu\in \bQ$. But the functor $U_0$ is faithful, since it sends a matrix with entries in $\bC[z^\pm]$ to the same matrix viewed as having entries in $\O_0$. Hence $f_\mu=0$, completing the proof.
\end{proof}

\begin{example}
\label{notsurj}
The second functor in Theorem \ref{above} is not essentially surjective. For $k\in \bZ$ let $L_k=\bC[z^\pm]\cdot e$ with $\Phi(e)=z^k\cdot e$, which is pure of slope $k$. Take $k>0$. By Lemma \ref{exts} the space $\Ext^1(L_0,L_k)\isom H^1(L_k)$ is the cokernel of the map $\bC[z^\pm]\to \bC[z^\pm]$ sending $z^n$ to $q^n\cdot z^{n+k}-z^n$, and so has dimension $k$. Let
\[0\lra L_k\lra E\lra L_0\lra 0\]
be a non-split extension. We claim that $E$ has no ascending filtration. Indeed, since the slopes of $U_0(E)$ are $0$ and $k$, by additivity of the Newton polygon \cite[Th{\'e}or{\`e}me 2.3.1]{sauloy}, the first step of such a filtration would be a submodule $L\subset E$ of rank one which is pure of slope $0$. A nonzero morphism between objects of rank one in the abelian category $\qdm/\bC[z^\pm]$ is an isomorphism, because its kernel and cokernel have rank zero. If the composite $L\to E\to L_0$ were zero we would get a nonzero morphism $L\to L_k$, which is impossible since these objects have different slopes. Thus the composite $L\to E\to L_0$ is an isomorphism, which splits the extension. In particular, the essential image of the second functor in \eqref{forget} is not closed under extensions, and the group $\Ext^1$ between two objects of $(\qdm/\bC[z^\pm])^+$ can be strictly smaller than the group computed in $\qdm/\bC[z^\pm]$.
\end{example}

The analogue of the following result for the functor $U_0^+$ is \cite[Theorem 4.3]{vdP}.

\begin{thm}
\label{sunny}
The base-changes  $\O_0\subset \Oc$ and $\O_\infty\subset \Oc$ induce equivalences
\begin{equation}
\label{equiv_filt}V_0^+\colon (\qdm/\O_0)^+\lra (\qdm/\Oc)^+, \qquad V_\infty^+\colon (\qdm/\O_\infty)^+\lra (\qdm/\Oc)^+.\end{equation}
\end{thm}

\begin{proof}
By the symmetry \eqref{iota} it is enough to consider $V_0^+$. We apply the equivalence criterion Theorem \ref{abs} to the exact functor $\qdm/\O_0\to \Coh(C_q)$ obtained by composing $V_0$ with the inverse of \eqref{ellcurve2}. By Theorem \ref{above} the category $(\qdm/\O_0)^+$ is equivalent to $\qdm/\O_0$, which has global dimension $\leq 1$ by Lemma \ref{exts}. The finite length condition is immediate for both $(\qdm/\O_0)^+$ and $(\qdm/\Oc)^+$, because in each case the objects are free modules or vector bundles, and a proper subobject has strictly smaller rank. Condition (ii) is Prop. \ref{a}. For condition (iii), note that by Prop. \ref{a} any pure objects $M_i$ of $\qdm/\O_0$ are of the form $U_0(S_i)$ with $S_i$ pure. Thus condition (iii) is the second equality of Prop. \ref{b}.
\end{proof}

\subsection{Completion of proof}

There is a commutative diagram of functors
 \begin{equation}
\label{cart_diag1}\begin{tikzcd}\qdm/\bC[z^\pm]\arrow{d}[swap]{ U_\infty}\arrow{r}{U_0} &\qdm/\O_0\arrow{d}{V_0} \\  \qdm/\O_\infty\ar{r}{V_\infty}& \qdm/\Oc
\end{tikzcd}\end{equation}

 \begin{thm}
 \label{fibre}
 This square is a fibre product (i.e. is 2-Cartesian).
 \end{thm}

 \begin{proof}
 First suppose given objects $M_1,M_2\in \qdm/\bC[z^\pm]$ and morphisms $f_0\colon U_0(M_1)\to U_0(M_2)$ and $f_\infty\colon U_\infty(M_1)\to U_\infty(M_2)$ such that $V_0(f_0)=V_\infty(f_\infty)$. We must show that there is a unique $f\colon M_1\to M_2$ such that $U_0(f)=f_0$ and $U_\infty(f)=f_\infty$.

 Take representatives $M_i=(\bC[z^\pm]^{\oplus n_i},A_i)$ with matrices $A_i\in \GL_{n_i}(\bC[z^\pm])$. If $R$ is one of the algebras
 in \eqref{diagram}  then, as in \eqref{back}, a morphism $R\tensor_{\bC[z^\pm]}M_1\to R\tensor_{\bC[z^\pm]} M_2$ is a matrix $P\in \Hom_R(R^{\oplus n_1},R^{\oplus n_2})$, satisfying the relation
 \begin{equation}
 \label{star}P(z)\cdot A_1(z)=A_2(z)\cdot P(qz).\end{equation}
 Thus we are being given two matrices $P_0(z),P_\infty(z)$ whose entries are holomorphic on $\bC^*$ and extend meromorphically over $0$, $\infty$ respectively. Moreover their entries coincide when restricted to $\bC^*$. But then $P_0(z)=P_\infty(z)$ and the entries are meromorphic functions on $\bP^1$ with poles at most at $z=0,\infty$. Since any such function lies in $\bC[z^\pm]$,  we obtain a matrix $P(z)$ satisfying \eqref{star} with entries in $\bC[z^\pm]$. This defines the required morphism $f\colon M_1\to M_2$.
 
 Now suppose given objects $M_0\in \qdm/\O_0$ and $M_\infty\in \qdm/\O_\infty$ and an isomorphism $\theta\colon V_0(M_0)\isom V_\infty(M_\infty)$. 
We must construct an object $M\in \qdm/\bC[z^\pm]$ and isomorphisms $\alpha_0\colon M_0\to U_0(M)$ and $\alpha_\infty\colon M_\infty\to U_\infty(M)$ such that $V_\infty(\alpha_\infty)\circ \theta=V_0(\alpha_0)$. We can take representatives $M_0=(\O_0^{\oplus n},A_0)$ with $A_0\in \GL_n(\O_0)$ and $M_\infty=(\O_\infty^{\oplus n},A_\infty)$ with $A_\infty\in \GL_n(\O_\infty)$. The isomorphism $\theta$ is represented by a matrix $P\in \GL_n(\Oc)$ satisfying 
 \begin{equation}
 \label{relation}P(z)\cdot A_0(z)=A_\infty(z)\cdot P(qz).\end{equation}
The key ingredient is now the \emph{Birkhoff factorisation} of the matrix $P$: we claim that there is a (non-unique) factorisation $P=P_\infty^{-1}\cdot  P_0$ with $P_0\in \GL_n(\O_0)$ and $P_\infty\in \GL_n(\O_\infty)$. Indeed, gluing the trivial bundles on $\bP^1\setminus\{\infty\}$ and $\bP^1\setminus\{0\}$ using $P$ gives a holomorphic vector bundle on $\bP^1$, which by Grothendieck's theorem is isomorphic to a direct sum of line bundles. This means that $P=Q_\infty^{-1}\cdot D\cdot Q_0$ with $Q_0$ and $Q_\infty$ holomorphic and invertible on $\bP^1\setminus\{\infty\}$ and $\bP^1\setminus\{0\}$ respectively, and $D$ a diagonal matrix with entries of the form $z^{k_i}$. We can then take $P_0=D\cdot Q_0$ and $P_\infty=Q_\infty$. The relation \eqref{relation} becomes
 \[A(z):=P_0(z) \cdot A_0(z)\cdot P_0(qz)^{-1}=P_\infty(z)\cdot A_\infty(z)\cdot P_\infty(qz)^{-1}.\]
 Then the entries of $A(z)$ are holomorphic functions on $\bC^*$ which extend meromorphically over $0$ and $\infty$. Thus $A\in \GL_n(\bC[z^\pm])$ and the pair $(\bC[z^\pm]^{\oplus n},A)$ defines the required object $M\in \qdm/\bC[z^\pm]$. 
The matrices $P_0$ and $P_\infty$ define the required isomorphisms $\alpha_0$ and $\alpha_\infty$, and the compatibility with $\theta$ is the relation $P_\infty\cdot P=P_0$.
\end{proof}

Given a $q$-difference module over  $\bC[z^\pm]$ we can base-change it using the inclusions $\bC[z^\pm]\subset \O_0$ and $\bC[z^\pm]\subset \O_\infty$. The resulting $q$-difference modules over $\O_0$ and $\O_\infty$ have canonical  ascending filtrations by Theorem \ref{above}. Base-changing again via the inclusions $\O_0\subset \Oc$ and $\O_\infty\subset \Oc$ we obtain a $q$-difference module over $\Oc$ equipped with a double ascending filtration. We denote by $(\qdm/\Oc)^{++}$ the category whose objects are objects of $\qdm/\Oc$ equipped with two ascending filtrations, in the sense of Section \ref{sec}, and whose morphisms are morphisms in $\qdm/\Oc$ which preserve both filtrations.

\begin{thm}
\label{main}
The resulting functor
\[T\colon \qdm/\bC[z^\pm]\to \left(\qdm/\Oc\right)^{++}\]
is an equivalence.
\end{thm}

\begin{proof}
Choosing a quasi-inverse to the first functor in \eqref{forget} gives an equivalence
\begin{equation}
\label{equiv_C}C_0\colon \qdm/\O_0\to (\qdm/\O_0)^+.\end{equation}
It sends a $q$-difference module over $\O_0$ to its canonical ascending filtration. There is a similar equivalence $C_\infty\colon \qdm/\O_\infty\to (\qdm/\O_\infty)^+$. Since $V_0^+$ and $V_\infty^+$ are  equivalences by Theorem \ref{sunny},  the diagram 
\begin{equation}
\label{cart_diag2}\begin{tikzcd}\qdm/\bC[z^\pm]\arrow{d}[swap]{ V_\infty^+ \circ C_\infty\circ U_\infty}\arrow{rr}{V_0^+\circ C_0\circ U_0} &&(\qdm/\Oc)^+\arrow{d}{\forg} \\  (\qdm/\Oc)^+\ar{rr}{\forg}&& \qdm/\Oc
\end{tikzcd}\end{equation}
is also a fibre product, where the arrows labelled $\forg$ are the functors which forget the filtration, i.e. take the total object. Since the diagram\begin{equation}
\label{cart_diag_obv}\begin{tikzcd}(\qdm/\Oc)^{++}\arrow{d}[swap]{\forg}\arrow{r}{\forg} &(\qdm/\Oc)^+\arrow{d}{\forg} \\  (\qdm/\Oc)^+\ar{r}{\forg}& \qdm/\Oc
\end{tikzcd}\end{equation}
is obviously a fibre product, the claim follows from the universal property of fibre products.
\end{proof}

\section{Rational coefficients}
\label{rational}

In this section we extend Theorem \ref{main} to $q$-difference modules over the field $\bC(z)$ of rational functions. The argument follows the same pattern as before: we prove that a certain square of base-change functors is a fibre product, and then use the results of Section \ref{proofsec} to rewrite three of its corners in terms of vector bundles on $C_q$. The only difference is that the two bundles obtained from the points $0$ and $\infty$ are now identified only at the generic point of $C_q$.

\subsection{Fields of meromorphic functions}

We consider the following fields, each of which is preserved by $m_q^*$:
\begin{itemize}
\item the field $\bC(z)$ of rational functions,
\item the field $\cM_0$ of meromorphic functions on $\bP^1\setminus\{\infty\}$,
\item the field $\cM_\infty$ of meromorphic functions on $\bP^1\setminus\{0\}$,
\item the field $\cM$ of meromorphic functions on $\bC^*$.
\end{itemize}
There are inclusions $\bC(z)\subset \cM_0\subset \cM$ and $\bC(z)\subset \cM_\infty\subset \cM$, and also
\[\O_0\subset \cM_0\subset K_0, \qquad \O_\infty\subset \cM_\infty\subset K_\infty, \qquad \Oc\subset \cM.\]
For each of these fields $R$ we define the category $\qdm/R$ exactly as in Section \ref{prelim}. Since $R$ is a field, the subcategory $\qdm/R\subset \mod R[\Phi^\pm]$ is closed under kernels, cokernels and extensions, exactly as in Lemma \ref{abelian}, and is therefore abelian. The base-change functors associated to the above inclusions are exact and faithful. The equivalence $\iota$ of Remark \ref{iotarem} extends in the obvious way to an equivalence $\iota\colon \qdm/\cM_\infty\to \qdm/\cM_0$, and to auto-equivalences of $\qdm/\bC(z)$ and $\qdm/\cM$.

\begin{lemma}
\label{merozero}
The base-change functors
\[J_0\colon \qdm/\O_0\to \qdm/\cM_0, \qquad J_\infty\colon \qdm/\O_\infty\to \qdm/\cM_\infty,\]
are equivalences of categories.
\end{lemma}

\begin{proof}
By symmetry it is enough to consider $J_0$. The equivalence $G_0$ of Lemma \ref{equiv} factors as $G_0=H_0\circ J_0$, where $H_0\colon \qdm/\cM_0\to \qdm/K_0$ is the base-change functor. We claim that $H_0$ is fully faithful. Indeed, as in the proof of Lemma \ref{equiv}, a morphism between objects $H_0(\cM_0^{\oplus n_i},A_i)$ is given by a matrix $P$ with entries in $K_0$ satisfying $P(z)=A_2(z)\cdot P(qz)\cdot A_1(z)^{-1}$. The entries of $P$ are meromorphic on some disc $\{z\in \bC:|z|<r\}$, and since the entries of $A_2$ and $A_1^{-1}$ are meromorphic on $\bC$, this relation shows that they extend to meromorphic functions on $\{z\in \bC:|z|<|q|^{-1} r\}$. Repeating the argument shows that the entries of $P$ lie in $\cM_0$.

Since $G_0$ is essentially surjective so is $H_0$. Thus $H_0$ is an equivalence, and hence so is $J_0$.
\end{proof}

Given a vector bundle $E$ on $C_q$ we denote by $E_\eta$ its generic fibre, i.e. the space of rational sections of $E$. It is a finite-dimensional vector space over the function field $\bC(C_q)$.

\begin{lemma}
\label{generic}
Let $M_1,M_2$ be objects of $\qdm/\Oc$, corresponding under the equivalence \eqref{ellcurve2} to vector bundles $E_1,E_2$ on $C_q$. Then there is a natural isomorphism
\[\Hom_{\qdm/\cM}(\cM\tensor_{\Oc} M_1,\cM\tensor_{\Oc} M_2)\isom \Hom_{\bC(C_q)}(E_{1,\eta},E_{2,\eta}).\]
\end{lemma}

\begin{proof}
Let $N=M_1^\vee\tensor M_2$, which corresponds to the vector bundle $\cN=\cH om(E_1,E_2)$. By \eqref{homtens} the left-hand side is the space of $\Phi$-invariant elements of $\cM\tensor_{\Oc} N$. Since $N$ is the space of global sections of the bundle $\pi^*(\cN)$ on $\bC^*$, the space $\cM\tensor_{\Oc} N$ is the space of meromorphic sections of this bundle, and the $\Phi$-invariant elements are precisely the pullbacks of meromorphic sections of $\cN$ on $C_q$. Since $C_q$ is a projective variety, these are the rational sections of $\cN$, which are the elements of $\Hom_{\bC(C_q)}(E_{1,\eta},E_{2,\eta})$.
\end{proof}

The following result is a meromorphic analogue of the factorisation used in the proof of Theorem \ref{fibre}.

\begin{lemma}
\label{merofactor}
Every matrix $P\in \GL_n(\cM)$ can be written in the form $P=P_\infty^{-1}\cdot P_0$ with $P_0\in \GL_n(\cM_0)$ and $P_\infty\in \GL_n(\cM_\infty)$.
\end{lemma}

\begin{proof}
Let $\Sigma\subset \bC^*$ be the set of points at which $P$ or $P^{-1}$ has a pole. It is a closed discrete subset of $\bC^*$, but may accumulate at $0$ and at $\infty$. We write $\Sigma=\Sigma_0\sqcup \Sigma_\infty$ with
\[\Sigma_0=\{z\in \Sigma: |z|\geq 1\}, \qquad \Sigma_\infty=\{z\in \Sigma:|z|<1\},\]
so that $\Sigma_0$ is a closed discrete subset of $\bC$, and $\Sigma_\infty$ is a closed discrete subset of $\bP^1\setminus\{0\}$.

Define a sheaf $\cW$ on $\bC$ as follows: a section of $\cW$ over an open subset $U\subset \bC$ is a meromorphic map $v\colon U\to \bC^n$ which is holomorphic on $U\setminus \Sigma_0$, and such that $P\cdot v$ is holomorphic at each point of $U\cap \Sigma_0$. Near a point of $\bC\setminus \Sigma_0$ the sheaf $\cW$ coincides with the sheaf of holomorphic maps to $\bC^n$, and near a point of $\Sigma_0$ the map $v\mapsto P\cdot v$ identifies it with this sheaf. Thus $\cW$ is the sheaf of sections of a holomorphic vector bundle of rank $n$ on $\bC$. This bundle is trivial \cite[Section 30]{forster}, so we can find a matrix $S\in \GL_n(\cM_0)$ whose columns are sections of $\cW$ forming a basis of each fibre. Then $S^{\pm 1}$ is holomorphic on $\bC\setminus \Sigma_0$, and $(P\cdot S)^{\pm 1}$ is holomorphic at each point of $\Sigma_0$. It follows that the matrix $P'=P\cdot S$ and its inverse are holomorphic on $\bC^*\setminus \Sigma_\infty$.

Applying the same argument to the matrix $(P')^{-1}$ and the subset $\Sigma_\infty\subset \bP^1\setminus\{0\}$ gives a matrix $S'\in \GL_n(\cM_\infty)$ such that $P''=(S')^{-1}\cdot P'$ and its inverse are holomorphic on $\bC^*$. Thus $P''\in \GL_n(\Oc)$, and as in the proof of Theorem \ref{fibre} we can write $P''=Q_\infty^{-1}\cdot Q_0$ with $Q_0\in \GL_n(\O_0)$ and $Q_\infty\in \GL_n(\O_\infty)$. Then $P=S'\cdot P''\cdot S^{-1}$ has the required form, with $P_0=Q_0\cdot S^{-1}$ and $P_\infty=Q_\infty\cdot (S')^{-1}$.
\end{proof}

\subsection{Riemann-Hilbert correspondence}

In this section we prove Theorem \ref{qrhrat} from the introduction, following the same strategy as in Section \ref{proofsec}. We begin with the following analogue of Theorem \ref{fibre}.

\begin{thm}
\label{merofibre}
The commutative diagram of base-change functors
\begin{equation}
\label{cart_diag_rat}\begin{tikzcd}\qdm/\bC(z)\arrow{d}\arrow{r} &\qdm/\cM_0\arrow{d} \\  \qdm/\cM_\infty\ar{r}& \qdm/\cM
\end{tikzcd}\end{equation}
is a fibre product.
\end{thm}

\begin{proof}
The proof is the same as that of Theorem \ref{fibre}. For the statement about morphisms we use the fact that a function on $\bC^*$ which extends meromorphically over both $0$ and $\infty$ is a meromorphic function on $\bP^1$, and hence lies in $\bC(z)$. For the statement about objects, suppose given objects $(\cM_0^{\oplus n},A_0)$ and $(\cM_\infty^{\oplus n},A_\infty)$, and an isomorphism between their base-changes to $\cM$, represented by a matrix $P\in \GL_n(\cM)$ satisfying $P(z)\cdot A_0(z)=A_\infty(z)\cdot P(qz)$. Taking a factorisation $P=P_\infty^{-1}\cdot P_0$ as in Lemma \ref{merofactor} gives
\[A(z):=P_0(z) \cdot A_0(z)\cdot P_0(qz)^{-1}=P_\infty(z)\cdot A_\infty(z)\cdot P_\infty(qz)^{-1}.\]
The entries of $A$ and $A^{-1}$ lie in $\cM_0\cap \cM_\infty=\bC(z)$, so $(\bC(z)^{\oplus n},A)$ is an object of $\qdm/\bC(z)$, and the matrices $P_0$ and $P_\infty$ define the required isomorphisms.
\end{proof}

Recall from Section \ref{ascsec} that the objects of the category $(\qdm/\Oc)^+$ can be viewed as vector bundles on $C_q$ equipped with an ascending filtration by subbundles, whose factors are semistable of strictly increasing slope. We denote by
\[W\colon (\qdm/\Oc)^+\to \qdm/\cM\]
the functor which forgets the filtration and then applies the base-change $\cM\tensor_{\Oc}-$.

We denote by $(\qdm/\Oc)^{+|+}$ the category whose objects are triples $(F^\bullet E_0,F^\bullet E_\infty,\theta)$ consisting of two objects of $(\qdm/\Oc)^+$, and an isomorphism $\theta\colon W(F^\bullet E_0)\to W(F^\bullet E_\infty)$ in $\qdm/\cM$. A morphism from $(F^\bullet E_0,F^\bullet E_\infty,\theta)$ to $(F^\bullet E'_0,F^\bullet E'_\infty,\theta')$ is a pair of morphisms
\[f_0\colon F^\bullet E_0\to F^\bullet E'_0, \qquad f_\infty\colon F^\bullet E_\infty\to F^\bullet E'_\infty\]
in $(\qdm/\Oc)^+$ such that $\theta'\circ W(f_0)=W(f_\infty)\circ \theta$.

By Lemma \ref{generic}, an object of $(\qdm/\Oc)^{+|+}$ is the same thing as a pair of vector bundles on $C_q$, each equipped with an ascending filtration, together with an isomorphism between their generic fibres. There is a fully faithful functor
\begin{equation}
\label{diag_embed}\Delta\colon (\qdm/\Oc)^{++}\to (\qdm/\Oc)^{+|+}\end{equation}
which sends an object $E$ with two ascending filtrations $F_0^\bullet E$ and $F_\infty^\bullet E$ to the triple $(F_0^\bullet E,F_\infty^\bullet E,\id)$. Its essential image consists of the triples for which $\theta$ is induced by an isomorphism $E_0\to E_\infty$ in $\qdm/\Oc$.

\begin{thm}
\label{mainrat}
There is an equivalence of categories
\[\widetilde{T}\colon \qdm/\bC(z)\to (\qdm/\Oc)^{+|+}.\]
Moreover the base-change functor $B\colon \qdm/\bC[z^\pm]\to \qdm/\bC(z)$ is fully faithful, and there is a commutative diagram
\begin{equation}
\label{compare_rat}\begin{tikzcd}\qdm/\bC[z^\pm]\arrow{d}[swap]{B}\arrow{r}{T} &(\qdm/\Oc)^{++}\arrow{d}{\Delta} \\  \qdm/\bC(z)\ar{r}{\widetilde{T}}& (\qdm/\Oc)^{+|+}
\end{tikzcd}\end{equation}
in which the top arrow is the equivalence of Theorem \ref{main}.
\end{thm}

\begin{proof}
Choosing quasi-inverses to the equivalences of Lemma \ref{merozero} and Theorem \ref{above}, and composing with the equivalences of Theorem \ref{sunny}, gives equivalences
\[D_0\colon \qdm/\cM_0\to (\qdm/\Oc)^+, \qquad D_\infty\colon \qdm/\cM_\infty\to (\qdm/\Oc)^+,\]
together with isomorphisms of functors between $W\circ D_0$ and $W\circ D_\infty$ and the base-change functors appearing in \eqref{cart_diag_rat}. By Theorem \ref{merofibre} the square \eqref{cart_diag_rat} is a fibre product. Replacing the categories $\qdm/\cM_0$ and $\qdm/\cM_\infty$ using the equivalences $D_0$ and $D_\infty$ gives a fibre product
\begin{equation*}
\begin{tikzcd}\qdm/\bC(z)\arrow{d}\arrow{r} &(\qdm/\Oc)^+\arrow{d}{W} \\  (\qdm/\Oc)^+\ar{r}{W}& \qdm/\cM.
\end{tikzcd}\end{equation*}
By definition, the category $(\qdm/\Oc)^{+|+}$ is also a fibre product of the functor $W$ with itself, so the first claim follows from the universal property of fibre products.

The diagram \eqref{compare_rat} commutes because $D_0\circ J_0\isom V_0^+\circ C_0$ and $D_\infty\circ J_\infty\isom V_\infty^+\circ C_\infty$ by construction. To show that $B$ is fully faithful, let $(\bC[z^\pm]^{\oplus n_i},A_i)$ be objects of $\qdm/\bC[z^\pm]$, and let $P$ be a matrix with entries in $\bC(z)$ satisfying $P(z)=A_2(z)\cdot P(qz)\cdot A_1(z)^{-1}$. The set of poles of $P$ in $\bC^*$ is a finite set which is invariant under multiplication by $q^{-1}$, and is therefore empty. Thus the entries of $P$ lie in $\bC[z^\pm]$.
\end{proof}

\begin{remark}
\label{torsionremark}
The category $(\qdm/\Oc)^{+|+}$ can also be described in terms of filtrations with a torsion factor. Given an object $(F^\bullet E_0,F^\bullet E_\infty,\theta)$, we can use $\theta$ to view the vector bundles $E_0$ and $E_\infty$ as subsheaves of the constant sheaf with fibre $E_{0,\eta}$. Their sum $S=E_0+E_\infty$ is then a vector bundle containing $E_0$ and $E_\infty$ as subsheaves, with quotients $S/E_0$ and $S/E_\infty$ which are torsion sheaves. Conversely, a vector bundle $S$ together with two such subsheaves $E_0,E_\infty\subset S$, each equipped with an ascending filtration, determines an object of $(\qdm/\Oc)^{+|+}$. In this way $(\qdm/\Oc)^{+|+}$ becomes equivalent to the category of vector bundles $S$ equipped with two ascending filtrations in the extended sense that the last factor is allowed to be a torsion sheaf, subject to the additional condition that $S=E_0+E_\infty$.
\end{remark}

\section{Examples}
\label{examples}

In this section we collect some explicit examples illustrating Lemma \ref{equiv}, Theorem \ref{above} and Theorem \ref{main}.

\subsection{Gauge transformations}

Recall that an object $M\in \qdm/R$ with a basis $e_1,\dots,e_n$ is described by the matrix $A\in \GL_n(R)$ defined by $\Phi(e_j)=\sum_i A_{ij}\cdot e_i$. If $\tilde{e}_j=\sum_i T_{ij}\cdot e_i$ is another basis, with $T\in \GL_n(R)$, then the matrix of $\Phi$ with respect to the new basis is
\begin{equation}
\label{gaugeformula}\tilde{A}=T^{-1}\cdot A\cdot m_q^*(T),\end{equation}
in agreement with \eqref{back}. Taking $T=A$ shows in particular that the matrices $A$ and $m_q^*(A)$ define isomorphic objects. In the rank one case, if $\Phi(e)=f\cdot e$ and $\tilde{e}=t\cdot e$ then $\Phi(\tilde{e})=t(z)^{-1}f(z)t(qz)\cdot \tilde{e}$.

\begin{example}[Rank one over $K_0$]
\label{exrankone}
Let $M=K_0\cdot e$ with $\Phi(e)=f\cdot e$ for some $f\in K_0^*$. We can write
\[f(z)=c\cdot z^m\cdot \exp(g(z)), \qquad g(z)=\sum_{n\geq 1} g_n z^n,\]
with $c\in \bC^*$, $m\in \bZ$ and $g$ a convergent power series. Set $t(z)=\exp\big(\sum_{n\geq 1} t_n z^n\big)$. Then
\[t(z)^{-1}\cdot \exp(g(z))\cdot t(qz)=\exp\Big(\sum_{n\geq 1}\big((q^n-1)t_n+g_n\big)z^n\Big),\]
so the choice $t_n=g_n/(1-q^n)$, which defines a convergent power series, gives a basis $\tilde{e}=t\cdot e$ of $M$ with $\Phi(\tilde{e})=c z^m\cdot \tilde{e}$. Thus $M$ is pure of slope $m$, and is the base-change of the object $\bC[z^\pm]\cdot \tilde{e}$ of $\qdm/\bC[z^\pm]$. This is an explicit instance of Lemma \ref{equiv}.
\end{example}

\begin{example}[Rank two over $K_0$]
\label{exranktwo}
Take $f\in K_0$ and let $M_f\in \qdm/K_0$ be the object with basis $e_1,e_2$ and
\[\Phi(e_1)=z\cdot e_1+f\cdot e_2, \qquad \Phi(e_2)=e_2, \qquad A=\begin{pmatrix} z& 0\\ f & 1\end{pmatrix}.\]
The submodule $K_0\cdot e_2$ is pure of slope $0$ and the quotient is pure of slope $1$, so this is the canonical ascending filtration of $M_f$. Applying \eqref{gaugeformula} with $T=\begin{pmatrix} 1& 0\\ g & 1\end{pmatrix}$ and $g\in K_0$ replaces $f$ by
\begin{equation}
\label{cobound}f(z)+g(qz)-z\cdot g(z).\end{equation}
Write $f=\sum_n f_n z^n$. Since $f_n=0$ for $n\ll 0$, and $|f_n|$ grows at most geometrically as $n\to \infty$, the assumption $|q|<1$ ensures that the series
\begin{equation}
\label{afunctional}a(f):=\sum_{n\in \bZ} q^{n(n-1)/2}\cdot f_n\end{equation}
converges. We claim that there is an element $g\in K_0$ for which \eqref{cobound} is a constant function, and that the value of this constant is necessarily $a(f)$.

To prove this, take $g=\sum_n g_n z^n$ and $a\in \bC$. Comparing coefficients of $z^n$ shows that the equation $f(z)+g(qz)-z\cdot g(z)=a$ is equivalent to the relations $f_n+q^n g_n-g_{n-1}=a\cdot \delta_{n,0}$ for $n\in \bZ$. Setting $c_n=q^{n(n+1)/2}\cdot g_n$ and multiplying by $q^{n(n-1)/2}$ these become
\begin{equation}
\label{crec}c_n-c_{n-1}=a\cdot \delta_{n,0}-q^{n(n-1)/2}\cdot f_n.\end{equation}
If $g\in K_0$ then $c_n=0$ for $n\ll 0$ and $c_n\to 0$ as $n\to \infty$, so summing \eqref{crec} over all $n\in \bZ$ gives $a=a(f)$. Conversely, take $a=a(f)$. Then the relations \eqref{crec} have a unique solution with $c_n=0$ for $n\ll 0$. Summing the relations with index $m\leq n$, and using the definition \eqref{afunctional} of $a(f)$, shows that for $n\geq 0$ it satisfies
\[c_n=a(f)-\sum_{m\leq n} q^{m(m-1)/2}\cdot f_m=\sum_{m>n} q^{m(m-1)/2}\cdot f_m.\]
The corresponding coefficients $g_n=q^{-n(n+1)/2}\cdot c_n$ vanish for $n\ll 0$, and for $n\geq 0$ are given by
\[g_n=\sum_{m>n} q^{m(m-1)/2-n(n+1)/2}\cdot f_m=\sum_{j\geq 1} q^{n(j-1)+j(j-1)/2}\cdot f_{n+j},\]
where we have put $m=n+j$. Since $|q|<1$ they grow at most geometrically as $n\to \infty$, so $g\in K_0$.

It follows that $M_f$ is isomorphic to the base-change of the object $N_a\in \qdm/\bC[z^\pm]$ defined by the matrix $\begin{pmatrix} z& 0\\ a & 1\end{pmatrix}$ with $a=a(f)$. Rescaling $e_1$ we can moreover take $a\in \{0,1\}$. The object $M_f$ is split precisely if $a(f)=0$. In the notation of Example \ref{notsurj}, this calculation shows that $\Ext^1(K_0\tensor L_1,K_0\tensor L_0)\isom H^1(K_0\tensor L_{-1})$ is one-dimensional, in agreement with \cite[Theorem 2.5]{vdP}, and \eqref{afunctional} is an explicit isomorphism of this space with $\bC$.
\end{example}

More generally, by \cite[Theorem 4.3]{vdP}, every object of $\qdm/K_0$ has a basis with respect to which the matrix of $\Phi$ lies in $\GL_n(\bC[z^\pm])$.

\subsection{An example for the main theorem}

Take $a\in \bC^*$ and let $M\in \qdm/\bC[z^\pm]$ be the object with basis $e_1,e_2$ and
\[\Phi(e_1)=e_2, \qquad \Phi(e_2)=-z\cdot e_1-a\cdot e_2, \qquad A=\begin{pmatrix} 0& -z\\ 1 & -a\end{pmatrix}.\]
Thus $e_1$ is a cyclic vector satisfying $(\Phi^2+a\Phi+z)\cdot e_1=0$. We shall compute the object $T(M)\in (\qdm/\Oc)^{++}$ of Theorem \ref{main}.

\smallskip

\noindent\emph{The filtration at $0$.} The Newton polygon of $\Phi^2+a\Phi+z$ at $z=0$ has slopes $0$ and $1$. Correspondingly there is a factorisation in the ring $K_0[\Phi^\pm]$
\[\Phi^2+a\Phi+z=\big(\Phi+a-m_q^*(B)\big)\cdot (\Phi+B),\]
where $B=\sum_{n\geq 1} B_n z^n$ is a convergent power series. Indeed, since $\Phi\cdot B=m_q^*(B)\cdot \Phi$, the right-hand side is $\Phi^2+a\Phi+(a-m_q^*(B))\cdot B$, so the condition on $B$ is that $\big(a-B(qz)\big)\cdot B(z)=z$. Comparing coefficients, this is equivalent to the recurrence
\[B_1=a^{-1}, \qquad a\cdot B_n=\sum_{\substack{k+l=n\\ k,l\geq 1}} q^k B_k B_l \quad (n\geq 2),\]
which determines the coefficients $B_n$ uniquely. To see that the resulting series converges, recall that the Catalan numbers $\gamma_m=\frac{1}{m+1}\binom{2m}{m}$ are determined by $\gamma_0=1$ and the recurrence
\[\gamma_{m+1}=\sum_{\substack{i+j=m\\ i,j\geq 0}} \gamma_i\gamma_j \quad (m\geq 0),\]
and satisfy $\gamma_m\leq 4^m$. Since $|q|<1$, induction on $n$ using the two recurrences gives $|B_n|\leq \gamma_{n-1}\cdot |a|^{1-2n}$, and it follows that $B$ converges for $|z|<|a|^2/4$.

The element $v=(\Phi+B)\cdot e_1=e_2+B\cdot e_1$ satisfies $\Phi(v)=-(a-m_q^*(B))\cdot v$. Thus $K_0\cdot v\subset K_0\tensor M$ is a submodule of rank one. Since $e_1,v$ is a basis of $K_0\tensor M$, and $\Phi(e_1)=e_2=v-B\cdot e_1$, the quotient by this submodule is spanned by the image $\bar{e}_1$ of $e_1$, which satisfies $\Phi(\bar{e}_1)=-B\cdot \bar{e}_1$. The power series $a-m_q^*(B)$ and $B$ have leading terms $a$ and $a^{-1}z$ respectively, so by Example \ref{exrankone} the submodule $K_0\cdot v$ is pure of slope $0$ and the quotient is pure of slope $1$. Thus $0\subset K_0\cdot v\subset K_0\tensor M$ is the canonical ascending filtration of $K_0\tensor M$.

The series $B$ has finite radius of convergence. Indeed, the equation $B(z)=z/(a-B(qz))$ shows that $B$ extends to a meromorphic function on $\bC$. Suppose that $B$ has no poles. The same equation shows that $B(z)\neq 0$ for $z\neq 0$, and that $B(z)\neq a$ for all $z\in \bC$. Thus $B=a+\exp(\varphi)$ for some entire function $\varphi$, and the equation $\exp(\varphi(z))=-a$ has the unique solution $z=0$. It follows that $\varphi$ omits all but one of the values $\log(-a)+2\pi i\cdot\bZ$, so by Picard's theorem $\varphi$ is constant, which is impossible. In particular the above factorisation is not defined over $\O_0$. This does not contradict Lemma \ref{equiv}: by Example \ref{exrankone} the submodule $K_0\cdot v$ has a generator $b_2$ with $\Phi(b_2)=-a\cdot b_2$, and the quotient has a generator with $\Phi$ acting by $-a^{-1}z$.

Choose a lift $b_1$ of this generator of the quotient. Then $\Phi(b_1)=-a^{-1}z\cdot b_1+h\cdot b_2$ for some $h\in K_0$, and replacing $b_1$ by $b_1+g\cdot b_2$ replaces $h$ by $h+a^{-1}z\cdot g(z)-a\cdot g(qz)$. Writing $z=a^2w$ and $g(z)=-a^{-1}\cdot \tilde{g}(w)$ this expression becomes $h(a^2w)+\tilde{g}(qw)-w\cdot \tilde{g}(w)$, which has the form \eqref{cobound}. As in Example \ref{exranktwo} it can therefore be used to make $h$ constant, and after rescaling $b_1$ we obtain $h=\epsilon\in \{0,1\}$. Thus $K_0\tensor M\isom K_0\tensor M_0$, where $M_0\in \qdm/\bC[z^\pm]$ is the object with basis $b_1,b_2$ and
\[\Phi(b_1)=-a^{-1}z\cdot b_1+\epsilon\cdot b_2, \qquad \Phi(b_2)=-a\cdot b_2,\]
equipped with the ascending filtration $0\subset \bC[z^\pm]\cdot b_2\subset M_0$. By Lemma \ref{equiv} we then also have $U_0(M)\isom U_0(M_0)$. We shall see below that $\epsilon=1$.

\smallskip

\noindent\emph{The filtration at $\infty$.} Set $u=z^{-1}$, so that $\Phi^{-1}\cdot u=q u\cdot \Phi^{-1}$. Applying $\Phi^{-2}$ to the relation $(\Phi^2+a\Phi+z)\cdot e_1=0$ and multiplying by $q^2u$ gives
\[(\Phi^{-2}+a q^2 u\cdot \Phi^{-1}+q^2 u)\cdot e_1=0.\]
The Newton polygon at $u=0$ of this operator, viewed as a polynomial in $\Phi^{-1}$, has the single slope $1/2$. Thus $U_\infty(M)$ is pure of slope $1/2$, and its canonical ascending filtration is trivial. By the classification of \cite[Section 1.4]{vdP}, $K_\infty\tensor M$ is isomorphic to the base-change of the object $M_\infty\in \qdm/\bC[z^\pm]$ with basis $e_1,e_2$ and $\Phi(e_1)=e_2$, $\Phi(e_2)=c z\cdot e_1$ for some $c\in \bC^*$ (comparing determinants shows that we can take $c=-1$), which is pure of slope $1/2$.

\smallskip

\noindent\emph{The object $T(M)$.} Let $E$ be the vector bundle on $C_q$ corresponding to $\Oc\tensor M$. By the calculation at $\infty$ it is semistable of rank $2$ and degree $1$, and is therefore indecomposable. On the other hand $E$ also corresponds to $\Oc\tensor M_0$, and if $\epsilon=0$ this is a direct sum of two line bundles. Thus $\epsilon=1$, and $K_0\tensor M$ is not split. The object $T(M)$ consists of the bundle $E$, the trivial filtration $F_\infty$, and the filtration $F_0$ given by
\[0\subset \cL\subset E,\]
where $\cL$ is the line bundle of degree $0$ corresponding to the rank one object with $\Phi(b)=-a\cdot b$, and $E/\cL$ is a line bundle of degree $1$. Note that $E$ is semistable, so its Harder-Narasimhan filtration is trivial, but it nonetheless carries a non-trivial ascending filtration.


\begin{thebibliography}{HKS}

\bibitem{atiyah} M. F. Atiyah, Vector bundles over an elliptic curve, Proc. London Math. Soc. (3) 7 (1957), 414--452.

\bibitem{del} P. Deligne, Th{\'e}orie de Hodge, II, Inst. Hautes {\'E}tudes Sci. Publ. Math. 40 (1971), 5--57.

\bibitem{eisenbud} D. Eisenbud, Commutative algebra with a view toward algebraic geometry, Graduate Texts in Mathematics 150, Springer-Verlag, New York, 1995.

\bibitem{forster} O. Forster, Lectures on Riemann surfaces, Graduate Texts in Mathematics 81, Springer-Verlag, New York, 1981.

\bibitem{HKS} F. Haiden, L. Katzarkov and C. Simpson, Spectral networks and stability conditions for Fukaya categories with coefficients, Comm. Math. Phys. 405 (2024), no. 11, Paper No. 264; arXiv:2112.13623.

\bibitem{helmer} O. Helmer, Divisibility properties of integral functions, Duke Math. J. 6 (1940), 345--356.

\bibitem{Ktalk} M. Kontsevich, Riemann-Hilbert correspondence for $q$-difference modules, lecture at IH{\'E}S, 8 June 2017, available at \texttt{https://www.carmin.tv}.

\bibitem{Moch} T. Mochizuki, Doubly periodic monopoles and $q$-difference modules, arXiv:1902.03551.

\bibitem{vdP} M. van der Put and M. Reversat, Galois theory of $q$-difference equations, Ann. Fac. Sci. Toulouse Math. (6) 16 (2007), no. 3, 665--718; arXiv:math/0507098.

\bibitem{sauloy} J. Sauloy, La filtration canonique par les pentes d'un module aux $q$-diff{\'e}rences et le gradu{\'e} associ{\'e}, Ann. Inst. Fourier (Grenoble) 54 (2004), no. 1, 181--210; arXiv:math/0210430.

\bibitem{sauloybook} J. Sauloy, Basic modern theory of linear complex analytic $q$-difference equations, Mathematical Surveys and Monographs 287, American Mathematical Society, Providence, RI, 2024.
\end{thebibliography}
\end{document}